\documentclass[11pt,a4paper]{article}
\usepackage[T1]{fontenc}
\usepackage{lmodern}
\usepackage{empheq}
\usepackage[margin=26mm]{geometry}
\usepackage{amsmath,amssymb,amsthm,mathtools,microtype,fancyhdr,xcolor}
\definecolor{ink}{HTML}{153D54}
\colorlet{ref}{red}
\usepackage[colorlinks=true,linkcolor=ink,citecolor=ink,urlcolor=ink,
pdfauthor={Daniel Hug and Maud Szusterman},
pdfsubject={Version 11, 30 December 2026},
pdfkeywords={Godbersen's inequality, mixed volumes, simplices, equality cases, stability, Banach-Mazur distance},
pdftitle={Equality and global stability in mixed Godbersen inequalities}]{hyperref}
\newtheorem{theorem}{Theorem}
\newtheorem{lemma}[theorem]{Lemma}
\newtheorem{proposition}[theorem]{Proposition}
\newcommand{\R}{\mathbb R}
\newcommand{\E}{\mathbb E}
\newcommand{\Prob}{\mathbb P}
\newcommand{\bm}{d_{\mathrm{BM}}}
\newcommand{\eps}{\varepsilon}
\newcommand{\conv}{\operatorname{conv}}
\newcommand{\dd}{\mathbf d}
\newcommand{\cc}{\mathbf c}
\newcommand{\cD}{\mathcal D}
\newcommand{\cE}{\mathcal E}
\newcommand{\cL}{\mathcal L}
\newcommand{\cM}{\mathcal M}
\newcommand{\cR}{\mathcal R}
\allowdisplaybreaks[1]
\newtheorem{corollary}[theorem]{Corollary}
\theoremstyle{remark}
\newtheorem{remark}{Remark}
\newcommand{\supp}{\operatorname{supp}}

\title{Equality and global stability in mixed Godbersen inequalities}
\author{Daniel Hug\thanks{Institute of Stochastics, Karlsruhe Institute of
Technology (KIT), 76128 Karlsruhe, Germany. \newline Email: daniel.hug@kit.edu} \ and Maud Szusterman\thanks{Centre Mathématique Laurent Schwartz, Ecole Polytechnique, France.\newline Email: maud.szusterman@polytechnique.edu\protect\newline
\emph{Use of artificial intelligence. OpenAI’s ChatGPT was used in developing the arguments, checking calculations and drafting the manuscript. Anthropic’s Claude was used to check an earlier version of the argument.}}}
\date{30 December 2026}
\begin{document}
\maketitle
\begin{abstract}
We determine the equality cases in the mixed-volume inequality
of Artstein-Avidan, Chor and Ostrover for three convex bodies in
$\R^n$. Equality holds precisely when the three bodies are homothets
of a common simplex. For convex bodies $A,B\subset\R^n$ and
$1\le j<n$, let $\varepsilon$ denote the relative deficit in the
two-body Godbersen inequality
$V_n(-A[j],B[n-j])\le\binom nj V_n(A[j],B[n-j])$.
The Banach--Mazur distances of $A$ and $B$ from a simplex are at
most $1+17n\varepsilon^{1/j}$ and $1+17n\varepsilon^{1/(n-j)}$,
respectively. Both exponents and the linear order of the coefficients
in $n$ are optimal. For sufficiently small deficits the two approximating
simplices can be chosen homothetic, with the same bounds on the dilation
factors. An example shows that a restriction on the deficit is necessary
for this simultaneous approximation.
In the three-body inequality the relative deficit can tend to zero
while all three bodies are centrally symmetric and each has
Banach--Mazur distance at least $n$ from every simplex.
We also obtain stability estimates for two Ruzsa inequalities
for convex bodies of equal volume.

\medskip
\noindent\textit{Keywords.} Godbersen's inequality, mixed volumes,
simplices, equality cases, stability, Banach--Mazur distance.

\smallskip
\noindent\textit{2020 Mathematics Subject Classification.}
Primary 52A39. Secondary 52A40, 52A27.
\end{abstract}

\setlength{\abovedisplayskip}{9pt plus 3pt minus 4pt}
\setlength{\belowdisplayskip}{9pt plus 3pt minus 4pt}

\section{Introduction and results}\label{sec:results}
In $\R^n$ we write $\langle x,y\rangle$ for the Euclidean scalar
product and $\|x\|$ for the corresponding norm. A convex body is a
compact convex set with nonempty interior. For any nonempty compact
convex set $K$ we denote its volume in the ambient space by $|K|_n$, or just $|K|$,
and its support function by $h_K(u)=\max_{x\in K}\langle x,u\rangle$,
$u\in\R^n$. We put $-K=\{-x:x\in K\}$ and
$w(K,u)=h_K(u)+h_K(-u)$. For unit $u$ this is the width of $K$
in direction $u$.

The mixed volume $V_n$ is normalized so that $V_n(K[n])=|K|_n$. If $b_1,\ldots,b_m$ are nonnegative integers with $\sum_i b_i=n$ and $K_1,\ldots,K_m\subset\R^n$ are nonempty compact convex sets, then the
coefficient of $\prod_i t_i^{b_i}$ in $|\sum_i t_i K_i|_n$, where
$t_i\geq 0$, is
$ \frac{n!}{\prod_i b_i!}\,V_n(K_1[b_1],\ldots,K_m[b_m])$;
numbers in brackets indicate multiplicities, $K_i[0]$ means that $K_i$ is omitted, and $K_i[1]=K_i$.
We usually write $V$ for $V_n$ in $\R^n$.
Our reference for the theory of mixed volumes used below is Schneider
\cite[Chapters~4, 5 and 7]{Sch}.

Let $n\ge2$, $1\le j<n$. For a positive integer $m$ put $[m]=\{1,\ldots,m\}$. Artstein-Avidan, Chor and
Ostrover \cite[Theorem~1.1]{ACO} proved that for nonempty compact
convex sets $K,L,M\subset\R^n$ one has
\begin{equation}\label{aco}
 |K| V(L[j],-M[n-j])
 \le \binom{n}{j} V(K[n-j],L[j])\,V(K[j],M[n-j]).
\end{equation}
We call two bodies $A$ and $B$ homothets if there exist $\lambda>0$ and $z\in \R^n$ such that $A=\lambda B+z$.

\begin{theorem}\label{three}
Let $K,L,M\subset\R^n$ be convex bodies. Equality in \eqref{aco} holds if and only if $K,L,M$ are
homothets of a common $n$-simplex.
\end{theorem}

For $K=L=M$, \eqref{aco} is the classical Godbersen inequality
of index $j$, whose equality case was determined in
\cite[Theorem~3]{FPS} and \cite[Theorem~1.2]{FKMW}.
For three bodies, our first aim is to show that equality forces
$K$ to be homothetic to one of $L$ and $M$. Once this is known,
cancellation in \eqref{aco} reduces the problem to the equality
case of the two-body inequality of \cite[Corollary~1.2]{ACO}.
Indeed, for convex bodies $A,B\subset\R^n$, setting $K=L=A$ and
$M=B$ in \eqref{aco}, cancelling
$|A|$ and reflecting all arguments in the mixed volume on the left
gives
\begin{equation}
\label{eq:twobodyineq}
V_n(-A[j],B[n-j])\leq \binom{n}{j} V_n(A[j],B[n-j]),
\end{equation}
which can also be obtained directly from \cite{KM}. Indeed,
denote by $\imath_1,\imath_2,\Delta:\mathbb R^n\to\mathbb R^{2n}$ the two block coordinate embeddings and the diagonal embedding respectively. By monotonicity of mixed volume and  since $\Delta A\subseteq A^2=\imath_1 A+\imath_2 A$, we get
\[
 L_j :=\binom{2n}{n}V_{2n}(\Delta A[n],\imath_1A[j],\imath_2B[n-j])
\leq
\binom{2n}{n}V_{2n}(A^2[n],\imath_1A[j],\imath_2B[n-j])
 =:  R_j.
\]
The left-hand side and right-hand side of this inequality rewrite as
\[L_j\overset{(\heartsuit)}{=}\binom{2n}{n}V_{2n}(-\imath_1A[n],-\Delta A[j],\imath_2B[n-j])
\overset{(\clubsuit)}{=}|A|V_n(-A[j],B[n-j]) \]
and
\[R_j 	\overset{(\diamondsuit)}{=}\binom{n}{j} |A| V_n(A[j],B[n-j]),\]
where $({\scriptstyle\diamondsuit})$ holds by multilinearity
(and since $\dim(A),\dim(B)\leq n$) and by the projection formula for mixed volumes {\cite[Theorem 5.3.1]{Sch}},  $(\heartsuit)$ follows by using the volume-preserving linear transform $T(x,y)=(-x,y-x)$, and   $({\scriptstyle\clubsuit})$  is implied by the projection formula.

For convex bodies $A,B\subset\R^n$, the mixed volume
$V(A[j],B[n-j])$ is positive. We define the relative deficit in
\eqref{eq:twobodyineq} by
\begin{equation}\label{def}
 \delta_j(A,B)=1-
 \frac{V(-A[j],B[n-j])}{\binom{n}{j} V(A[j],B[n-j])}.
\end{equation}
It belongs to $[0,1)$ and is invariant under translations and
positive dilations of either body, as well as under a common
invertible affine transformation. Reflection of all arguments gives
$\delta_j(A,B)=\delta_{n-j}(B,A)$. For $A=B$ we write
$\delta_j(A)=\delta_j(A,A)=\delta_{n-j}(A,A)$ for the deficit in
the classical Godbersen inequality of index $j$.

Fix an $n$-simplex $S_n$. The Banach--Mazur distance of a convex
body $A$ from $S_n$ is
\[
  \bm(A,S_n)
  = \min\Big\{\lambda\geq 1 : \exists\, z\in\R^n,\
  \exists\, T\in\operatorname{Aff}(n),\quad
  T(S_n)\subseteq A\subseteq z+\lambda T(S_n)\Big\}
\]
where $\operatorname{Aff}(n)$ denotes the group of invertible
affine transformations of $\R^n$.
\begin{theorem}\label{main}
Let $1\leq j\leq n-1$. If  $A,B\subset\R^n$ are convex bodies, then $\delta_j(A,B)=0$ if and only if
$A$ and $B$ are homothets of a common simplex.
Writing $\eps:=\delta_j(A,B)$, we have
\begin{empheq}[left=\empheqlbrace]{align}
 \bm(A,S_n)-1&\leq17n\eps^{1/j},\label{da}\\
 \bm(B,S_n)-1&\leq17n\eps^{1/(n-j)}.\label{db}
\end{empheq}
For any $j\in[n-1]$, both exponents are best possible.
The linear dependence on $n$ is also optimal.
\end{theorem}

Interchanging $(A,j)$ and $(B,n-j)$ gives \eqref{db} from
\eqref{da}. For sufficiently small deficits both estimates also
follow from Theorem~\ref{joint} below. We give an explicit sufficient
condition immediately after its statement.

Taking $A=B$ in Theorem~\ref{main} gives
$\bm(A,S_n)-1\le17n\eps^{1/\min\{j,n-j\}}$.
This has the optimal exponent and the optimal order in $n$ for the
classical Godbersen inequality, as discussed in
Corollary~\ref{classicaltwo} and \cite[Theorem~1]{Global}.

\paragraph{Simultaneous approximation.}
The two distances in \eqref{da} and \eqref{db} allow independent
choices of the approximating simplices. For example, two
nonhomothetic simplices $A,B$ satisfy $\bm(A,S_n)=\bm(B,S_n)=1$,
whereas $\delta_j(A,B)>0$ by Section~\ref{sec:eq}. We therefore
ask how closely $A$ and $B$ can be approximated by homothets of
a common simplex.

Given two convex bodies $A, M\subset \R^n$, we recall that the relative inradius of $A$ with respect to $M$ is
$r(A,M)=\max \{\lambda>0 : x+\lambda M\subseteq A \text{ for some }x\in \R^n\}.$
Given a convex body $A$ and a simplex $S\supseteq A$, denote $T(A,S)=1-r(A,S) \in [0,1)$. Clearly,
\[
 \min_{\substack{\ S\ {\rm simplex} \\ S\supseteq A}} T(A,S)
                  =1-\frac{1}{\bm(A,S_n)}.
\]
\begin{theorem}\label{joint}
Let $A,B\subset\R^n$ be convex bodies and let $1\le j<n$.
After interchanging $(A,j)$ and $(B,n-j)$ if necessary, suppose
that $1\le j\le\lfloor n/2\rfloor$. Put $\eps=\delta_j(A,B)$.
There are homothetic simplices $S_A\supseteq A$ and $S_B\supseteq B$
such that
\begin{equation}\label{common}
 T(A,S_A)\le6n\eps^{1/j},\qquad
 T(B,S_B)\le12n\eps^{1/(n-j)}.
\end{equation}
Both exponents in \eqref{common} are optimal. Moreover, a coefficient
$c_n$ in the estimate $T(A,S_A)\le c_n\eps^{1/j}$, uniform for
$1\le j\le\lfloor n/2\rfloor$, must grow at least linearly in $n$.
\end{theorem}

Theorem~\ref{joint} holds for every value of the deficit.
To obtain the bounds \eqref{da} and \eqref{db} with homothetic
approximating simplices, it suffices to assume
\[
 \eps\le (42n)^{-\max\{j,n-j\}}.
\]
Indeed, let $j\le n-j$ and choose $S_A,S_B$ as in
Theorem~\ref{joint}. For $D\in\{A,B\}$ put
$\lambda_D=(1-T(D,S_D))^{-1}=r(D,S_D)^{-1}$,
so that $x_D+\lambda_D^{-1}S_D\subseteq D\subseteq S_D$
for some $x_D\in\R^n$.
Since $6n\eps^{1/j}\leq \frac17$, the first bound in
\eqref{common} gives
\[
 \bm(A,S_n)-1\leq \lambda_A-1=\frac{T(A,S_A)}{1-T(A,S_A)} \leq \frac{6n\eps^{1/j}}{1-\frac{1}{7}} =7n\eps^{1/j}.
\]
Similarly, since $12n\eps^{1/(n-j)}\leq \frac27$, the second
bound in \eqref{common} yields
\[
 \bm(B,S_n)-1\le\lambda_B-1=\frac{T(B,S_B)}{1-T(B,S_B)}
 \leq\frac75\cdot12n\eps^{1/(n-j)}
 \leq17n\eps^{1/(n-j)}.
\]
The need for a restriction on the deficit is illustrated by the
simplices
\[
 A=\conv\{0,e_1,\ldots,e_n\},\qquad
 B=\conv\{0,se_1,e_2,\ldots,e_n\},\qquad s\ge1,
\]
where $e_1,\ldots,e_n$ are the standard basis vectors.
In Section~\ref{sec:sharp} we prove that
\[
 \delta_j(A,B)=\frac jn\left(1-\frac1s\right),\qquad
 \min_{S_A,S_B}\max\{\lambda_A,\lambda_B\}=\sqrt{s},
\]
where the minimum is over homothetic simplices containing $A$ and
$B$, respectively. Thus the least possible value of the larger
dilation factor tends to infinity as $s\to\infty$, although
$\delta_j(A,B)<j/n$ and both individual distances are one.

\paragraph{Structure of the paper.}
Section~\ref{sec:eq} proves the equality assertion of Theorem~\ref{main}.
The proof of Theorem~\ref{three} uses Proposition~\ref{criterion}
of Section~\ref{sec:faces} in both directions. It first translates
equality in \eqref{aco} into an intersection condition on exposed
faces of $K$, with the two sets of directions determined by $L$
and $M$, respectively. Using the decomposition of directions in
Section~\ref{sec:split} and the simultaneous intersection property
in Section~\ref{sec:lift}, we obtain a condition in which both sets
of directions are determined by the same body. In
Section~\ref{sec:division} we apply Proposition~\ref{criterion}
in reverse to deduce a mixed-volume identity that forces the
required homothety.

Section~\ref{sec:consequences} treats further inequalities in
\cite{ACO}. The example following Corollary~\ref{intersectionrs}
shows that the deficit in \eqref{aco} can tend to zero even for
three centrally symmetric bodies, each at Banach--Mazur distance
at least $n$ from a simplex. To prove the stability estimates in
Theorems~\ref{main} and~\ref{joint}, we first pass from the reflection
of $j$ copies of $A$ to the reflection of a single copy.
Lemma~\ref{comparison} in Section~\ref{sec:product} relates the
corresponding deficits by means of averages over partitions of $n$.
Sections~\ref{sec:small} and~\ref{sec:large} estimate these averages.
Section~\ref{sec:geometry} converts the resulting mixed-volume
bounds into geometric estimates for $A$ and $B$.

Section~\ref{sec:sharp} shows that the exponents in
Theorems~\ref{main} and~\ref{joint} are best possible and that the
linear dependence on $n$ in \eqref{da} and \eqref{db} is necessary.
In Section~\ref{sec:ruzsa}, Theorem~\ref{th:ruzsa} gives stability
estimates for the two Ruzsa inequalities in \cite[Theorem~3.2]{ACO}
when the three bodies have equal volume. In the inequality involving
$L-M$, the sharp bound on the loss of scale holds simultaneously
for $L$ and $M$ in every dimension $n\ge4$. The truncated simplices
of Section~\ref{sec:sharp} again show that the exponents are optimal.

\section{A short proof of the equality case in the two-body Godbersen inequality}\label{sec:eq}
Let $A,B\subset\R^n$ be convex bodies. Put $\eps=\delta_j(A,B)$ for some $1\le j\le n-1$. We first show how to deduce equality in
Minkowski's first inequality from $\eps=0$. To this end, we compare
$V(A[j],B[n-j])$ with the two mixed volumes obtained by changing
one argument. Multiplying the resulting bounds will allow us to
estimate the deficit in the product of Minkowski's first inequalities
for $(A,B)$ and $(B,A)$.

\begin{lemma}\label{adj}
Let $1\le j<n$, put $\eps=\delta_j(A,B)$ and write
$v_k=V_n(A[k],B[n-k])$ for $0\le k\le n$. Then
\begin{equation}\label{adjacent}
 \frac{v_{j-1}}{v_j}\ge\frac{v_{n-1}}{v_n}
                  \left(1-\frac{n}{j}\eps\right),
 \qquad
 \frac{v_{j+1}}{v_j}\ge\frac{v_1}{v_0}
                  \left(1-\frac{n}{n-j}\eps\right).
\end{equation}
Consequently,
\begin{equation}\label{cross}
 0\le 1-\frac{|A|\,|B|}{V(A[n-1],B)V(A,B[n-1])}
 = 1-\frac{v_0 v_n}{v_1 v_{n-1}}\le \frac{n^2}{j(n-j)}\,\eps .
\end{equation}
If $\eps\le \frac{\min\{j,n-j\}}{n}$, the upper bound in \eqref{cross}
can be replaced by $\frac{n^2}{j(n-j)}\eps(1-\eps)$.
If $j=1$ or $j=n-1$, then it can be replaced by $n\eps$  (with no assumption on the deficit $\varepsilon$).
Moreover, the coefficient $n$ is best possible.
\end{lemma}
\begin{proof}
Also write $w_j=V_n(A[j],-B[n-j])$. Thus
the deficit $\eps=\delta_j(A,B)$ is defined via
$w_j=\binom nj(1-\varepsilon)v_j.$
Let \(\imath_1,\imath_2,\Delta:\mathbb R^n\to\mathbb R^{2n}\) denote the two block embeddings and the diagonal embedding, respectively.
As in \cite{KM}, using the projection lemma, the inclusions
\(\Delta A\subseteq A\times A\) and
\(\Delta B\subseteq B\times B\), and monotonicity of mixed volumes, we obtain
\begin{align*}
v_{n-1}w_j
&=\binom{2n}{n}
V_{2n}\big(\Delta A[n-1],\Delta B,
\imath_1A[j],\imath_2B[n-j]\big)\\
&
\leq\binom{2n}{n}
V_{2n}\big(A^2[n-1],B^2,
\imath_1A[j],\imath_2B[n-j]\big).
\end{align*}
Writing $B^2=\imath_1 B+\imath_2 B$ (and similarly for $A$) and expanding the right-hand side by multilinearity, and then applying the projection lemma once more yields
\[
v_{n-1}w_j
\leq \binom{n-1}{j}v_{n-1}v_j
+\binom{n-1}{j-1}v_nv_{j-1}
=\binom nj\left(
\frac{n-j}{n}v_{n-1}v_j
+\frac jn v_nv_{j-1}
\right).
\]
Dividing both sides by \(\binom njv_{n-1}v_j >0\), we obtain
\[
1-\varepsilon
\leq\frac{n-j}{n}
+\frac jn\frac{v_nv_{j-1}}{v_{n-1}v_j}.
\]
Rearranging gives the first half of \eqref{adjacent}.
The second half of \eqref{adjacent} follows by symmetry.

Now set
\[
X=\frac{v_nv_{j-1}}{v_{n-1}v_j},
\qquad
Y=\frac{v_0v_{j+1}}{v_1v_j},
\qquad
R=\frac{v_nv_0}{v_{n-1}v_1}.
\]
By the Alexandrov--Fenchel inequality, the sequence $(v_k)_{k=0}^n$
is log-concave. Hence $X,Y\leq1$ and
\[
XY=R\frac{v_{j-1}v_{j+1}}{v_j^2}\leq R\leq1.
\]
It follows from \eqref{adjacent} that
\[
0\leq1-R\leq1-XY
\leq(1-X)+(1-Y)
\leq\frac{n^2}{j(n-j)}\eps,
\]
proving \eqref{cross}. This holds even when the lower bounds in \eqref{adjacent} are negative.
Now assume that $\eps\leq\min\{j,n-j\}/n$, so that both lower bounds
are nonnegative. We then have
\[
R\geq XY
\geq\left(1-\frac nj\eps\right)
\left(1-\frac n{n-j}\eps\right)
=1-\frac{n^2}{j(n-j)}\eps(1-\eps).
\]

Finally, if $j=1$ or $j=n-1$, then $R=X$ or $R=Y$,
respectively, and \eqref{adjacent} directly yields
$1-R\le n\eps$. The coefficient $n$ is optimal. Indeed, the
example in \eqref{stretch} of Section~\ref{sec:sharp} gives equality
in this last estimate for every $\eps\in[0,1/n)$.
\end{proof}

\begin{proof}[Proof of the equality assertion in Theorem~\ref{main}]
By Minkowski's first inequality,
\begin{equation}
\label{eq:minkfirst}
 V(A[n-1],B)\ge |A|^{(n-1)/n}|B|^{1/n},\qquad
 V(A,B[n-1])\ge |A|^{1/n}|B|^{(n-1)/n}.
\end{equation}
Multiplying the two inequalities yields
\[
 V(A[n-1],B)V(A,B[n-1])\geq |A|\,|B|.
\]
If $\eps=0$, then \eqref{cross} gives equality in the product.
Since both factors are positive, equality holds in each inequality
in \eqref{eq:minkfirst}. Hence $A$ and $B$ are homothetic
\cite[Theorem~7.2.1]{Sch}. By homogeneity and translation
invariance, $\delta_j(A,A)=0$. Thus $A$ is a simplex by
\cite[Theorem~3]{FPS} or \cite[Theorem~1.2]{FKMW}.
Conversely, homothets of a common simplex give equality by the
classical simplex case.
\end{proof}

\section{Equality in the three-body Godbersen inequality and intersections of exposed faces}\label{sec:faces}
For a nonempty compact convex set $K$ and $u\in\R^n$ put
$K^u=\{x\in K:\langle x,u\rangle=h_K(u)\}$. In particular $K^0=K$.
We shall use the elementary equivalence
\begin{equation}\label{add}
 h_K(u_1+\cdots+u_k)=\sum_{i=1}^k h_K(u_i)
 \quad\Longleftrightarrow\quad \bigcap_{i=1}^k K^{u_i}\ne\varnothing .
\end{equation}
Indeed, for equality a maximizer of the sum must maximize every
summand. In this case the intersection is $K^{u_1+\cdots+u_k}$.

Write $B_d$ for the Euclidean unit ball in $\R^d$ and
$\mathbb{S}^{d-1}=\partial B_d$ for the unit sphere. The mixed area measure
is normalized by
\[
 V_d(Z,C_1,\ldots,C_{d-1})
 =\frac1d\int_{\mathbb{S}^{d-1}} h_Z\,\mathrm dS(C_1,\ldots,C_{d-1};\cdot).
\]
The support of a measure consists of the points each of whose open
neighborhoods has positive measure. We use $S_i(K,\cdot)=
S(K[i],B_n[n-1-i];\cdot)$ and define for $1\le a<n$ the closed set of vectors
\[
 \mathcal N_a(K)=\{0\}\cup\{tu:t>0,\ u\in\supp S_{n-a}(K,\cdot)\}.
\]
It is invariant under multiplication by positive scalars. The subscript
$a$ is chosen in view of the description in terms of dimensions of touching cones,
as explained in Section~\ref{sec:split}. In particular
$\mathcal N_1(K)$ uses the ordinary surface area measure.
We set $\mathcal N_0(K)=\{0\}$.

\begin{proposition}\label{criterion}
Let $K,L,M\subset\R^n$ be convex bodies and let $1\le j<n$.
Equality holds in \eqref{aco} if and only if
\begin{equation}\label{inc}
 K^u\cap K^v\ne\varnothing
 \quad(u\in\mathcal N_{n-j}(L),\ v\in\mathcal N_j(M)).
\end{equation}
\end{proposition}

The proof has two steps. We first reduce equality in \eqref{aco}
to the vanishing of one integral. This reduction also follows from
\cite[Lemma~2.10]{FKMW}. We then use a product formula to determine
the support of the measure in that integral.

Let $\imath_1,\imath_2,\Delta:\R^n\to\R^{2n}$ be given by $\imath_1x=(x,0)$, $\imath_2x=(0,x)$ and $\Delta x=(x,x)$ for $x\in\R^n$. Put
$X=\Delta K\subseteq Y=K\times K$ and define
\[
 W(Z_1,\ldots,Z_n)
 =V_{2n}(Z_1,\ldots,Z_n,\imath_1L[j],\imath_2M[n-j])
\]
for nonempty compact convex subsets $Z_i$ of $\R^{2n}$. By
\cite[Lemmas~2.1 and 2.2]{ACO}, the two sides of \eqref{aco} are
$\binom{2n}{n}W(X[n])$ and $\binom{2n}{n}W(Y[n])$, respectively.
Both are positive.

We use the following elementary support inclusion for mixed area measures
in any dimension. By repeated application of \cite[Lemma 7.6.15]{Sch}, replacing any number of unit balls in a mixed area measure by arbitrary nonempty compact convex sets can only decrease its support with respect to set inclusion.

\begin{lemma}\label{propag}
The identity $W(X[n])=W(Y[n])$ is equivalent to
\begin{equation}\label{test}
 W(X,Z_1,\ldots,Z_{n-1})=W(Y,Z_1,\ldots,Z_{n-1})
\end{equation}
for every choice of nonempty compact convex sets $Z_1,\ldots,Z_{n-1}$
in $\R^{2n}$. It suffices to test $n-1$ copies of the unit ball of
$\R^{2n}$.
\end{lemma}

\begin{proof}
Suppose first that $W(X[n])=W(Y[n])$. We show by induction on
$r\in\{0,\ldots,n-1\}$ that
\[
 W(X[k],Y[n-r-k],B_{2n}[r]),
 \qquad k=0,\ldots,n-r,
\]
is independent of $k$.

For $r=0$ this follows from $X\subseteq Y$ and the monotonicity
of mixed volumes, since
\[
 W(X[n])\le W(X[k],Y[n-k])\le W(Y[n])
\]
for every $k\in\{0,\ldots,n\}$.

Suppose that the assertion holds for some $r\le n-2$.
Fix $k\in\{0,\ldots,n-r-2\}$ and put
\[
 Q(U,V)=W(U,V,X[k],Y[n-r-2-k],B_{2n}[r])
\]
for nonempty compact convex sets $U,V\subseteq\R^{2n}$.
By the induction hypothesis,
\[
 Q(X,X)=Q(X,Y)=Q(Y,Y)=c.
\]
We have $c>0$, since $W(X[n])>0$, $X\subseteq Y$ and
$B_{2n}$ contains a positive multiple of $X$.

For $t>0$, the Alexandrov--Fenchel inequality gives
\[
 Q(X,Y+tB_{2n})^2
 \ge Q(X,X)\,Q(Y+tB_{2n},Y+tB_{2n}).
\]
By bilinearity, this amounts to
\[
 \bigl(c+tQ(X,B_{2n})\bigr)^2
 \ge c\bigl(c+2tQ(Y,B_{2n})+t^2Q(B_{2n},B_{2n})\bigr).
\]
Subtracting $c^2$ from both sides, dividing by $2ct$ and
letting $t\downarrow0$, we obtain
\[
 Q(X,B_{2n})\ge Q(Y,B_{2n}).
\]
The reverse inequality follows from $X\subseteq Y$ and
monotonicity. Consequently,
\[
 W(X[k+1],Y[n-r-2-k],B_{2n}[r+1])
 =
 W(X[k],Y[n-r-1-k],B_{2n}[r+1]).
\]
Since this holds for every $k\in\{0,\ldots,n-r-2\}$,
the induction step is complete.

Taking $r=n-1$, we obtain
\[
 W(X,B_{2n}[n-1])=W(Y,B_{2n}[n-1]).
\]

We next show that this identity suffices to obtain the asserted
equality for arbitrary nonempty compact convex sets
$Z_1,\ldots,Z_{n-1}\subseteq\R^{2n}$.
By the integral representation of mixed volumes,
\[
 0=\frac{1}{2n}\int_{\mathbb{S}^{2n-1}}(h_Y-h_X)(u)\,
 S(B_{2n}[n-1],\imath_1L[j],\imath_2M[n-j];\mathrm du).
\]
Since $h_Y-h_X$ is continuous and nonnegative, it vanishes on
\[
 \supp S(B_{2n}[n-1],\imath_1L[j],\imath_2M[n-j];\cdot).
\]
Repeated application of \cite[Lemma~7.6.15]{Sch} gives
\begin{align*}
 \supp S(Z_1,\ldots,Z_{n-1},\imath_1L[j],\imath_2M[n-j];\cdot)
 \subseteq
 \supp S(B_{2n}[n-1],\imath_1L[j],\imath_2M[n-j];\cdot).
\end{align*}
Hence
\begin{align*}
 &W(Y,Z_1,\ldots,Z_{n-1})-W(X,Z_1,\ldots,Z_{n-1})\\
 &\quad=\frac{1}{2n}\int_{\mathbb{S}^{2n-1}}(h_Y-h_X)(u)\,
 S(Z_1,\ldots,Z_{n-1},\imath_1L[j],\imath_2M[n-j];\mathrm du) =0.
\end{align*}

Conversely, suppose that
\[
 W(X,Z_1,\ldots,Z_{n-1})=W(Y,Z_1,\ldots,Z_{n-1})
\]
for all nonempty compact convex sets
$Z_1,\ldots,Z_{n-1}\subseteq\R^{2n}$.
Choosing $k$ copies of $X$ and $n-1-k$ copies of $Y$ for
$Z_1,\ldots,Z_{n-1}$, we obtain
\[
 W(X[k+1],Y[n-1-k])=W(X[k],Y[n-k])
\]
for $k=0,\ldots,n-1$. Thus $W(X[n])=W(Y[n])$.
\end{proof}

We next determine the support of the mixed area measure that occurs
when $Z_1=\cdots=Z_{n-1}=B_{2n}$ in \eqref{test}. We allow the two
coordinate subspaces to have different dimensions. In
Proposition~\ref{criterion} both have dimension $n$, whereas in
Section~\ref{sec:lift} one of the subspaces will have dimension one
and the corresponding list of bodies will be empty.

\begin{lemma}[Product formula for mixed area measures]\label{product-lemma}
Let $n,m\ge1$, $d=n+m$, and let
$\imath_1\colon\R^n\to\R^d$ and $\imath_2\colon\R^m\to\R^d$
be the coordinate embeddings $x\mapsto(x,0)$ and $y\mapsto(0,y)$.
Let $0\le j<n$, $0\le\ell<m$, and let $L_1,\ldots,L_j$ and
$M_1,\ldots,M_\ell$ be convex bodies in $\R^n$ and $\R^m$,
respectively. Put
\[
\begin{aligned}
 \nu_1&=S(L_1,\ldots,L_j,B_n[n-1-j];\cdot),\\
 \nu_2&=S(M_1,\ldots,M_\ell,B_m[m-1-\ell];\cdot),\\
 \mu&=S(\imath_1L_1,\ldots,\imath_1L_j,
         \imath_2M_1,\ldots,\imath_2M_\ell,B_d[d-1-j-\ell];\cdot).
\end{aligned}
\]
An empty list in the first or second line gives the surface area
measure of the corresponding unit ball. In dimension one this is
counting measure on $\mathbb{S}^0=\{-1,1\}$.

For every continuous function $f\colon\mathbb{S}^{d-1}\to\R$,
\begin{equation}\label{prod}
\begin{aligned}
 &\frac{(d-1)!}{j!\,\ell!\,(d-1-j-\ell)!}
      \int_{\mathbb{S}^{d-1}} f(w)\,\mu(\mathrm dw)\\
 &\quad=\binom{n-1}{j}\binom{m-1}{\ell}
  \int_{\mathbb{S}^{n-1}}\int_{\mathbb{S}^{m-1}}\int_0^{\pi/2}
          f(u\cos\theta,v\sin\theta)\\
 &\qquad\qquad{}\times
    (\cos\theta)^{n-1-j}(\sin\theta)^{m-1-\ell}\,
    \mathrm d\theta\,\nu_2(\mathrm dv)\,\nu_1(\mathrm du).
\end{aligned}
\end{equation}
For $i=1,2$ let $E_i=\{tu:t\ge0,\ u\in\supp\nu_i\}$. Then
\[
 \supp\mu=(E_1\times E_2)\cap\mathbb{S}^{d-1}.
\]
In particular, for $\ell=0$ and $\pi\colon\R^n\times\R^m\to\R^n$,
$\pi(x,y)=x$, one has
\[
 \supp\mu=\{w\in\mathbb{S}^{d-1}:\pi w\in E_1\}.
\]
\end{lemma}

\begin{proof}
For positive parameters $s_1,\ldots,s_j$ and $t_1,\ldots,t_\ell$
put
\[
 A=\sum_{i=1}^j s_iL_i,\qquad
 C=\sum_{r=1}^{\ell} t_rM_r,\qquad
 P=(A\times C)+B_d .
\]
An empty sum of sets denotes $\{0\}$ in the respective space.
We compute the coefficient of $s_1\cdots s_jt_1\cdots t_\ell$
in
\[
 \int_{\mathbb{S}^{d-1}} f(w)\,S_{d-1}(P,\mathrm dw)
\]
in two ways, with an empty product of parameters interpreted as $1$.
Since $P=\imath_1 A+\imath_2 C+B_d$, multilinearity gives the
coefficient
\[
 \frac{(d-1)!}{(d-1-j-\ell)!}
       \int_{\mathbb{S}^{d-1}} f(w)\,\mu(\mathrm dw).
\]
Indeed, each of the $j+\ell$ parameters must occur in a different
one of the $d-1$ arguments of the surface area measure, and every
remaining argument must be $B_d$.

\emph{Integration over the boundary.}
For $x\in\R^n$ and $y\in\R^m$ put
\[
 d_1(x)=\operatorname{dist}(x,A),\qquad
 d_2(y)=\operatorname{dist}(y,C).
\]
The squared distance of $(x,y)$ from $A\times C$ is
$d_1(x)^2+d_2(y)^2$. Thus
\[
 \partial P=\{(x,y):d_1(x)^2+d_2(y)^2=1\}.
\]
We first consider the relatively open subset $\Gamma$ of $\partial P$
on which both distances are positive. There we use the function
\[
 \Theta(x,y)=\arctan\frac{d_2(y)}{d_1(x)} .
\]
Outside a nonempty closed convex set the distance function is
continuously differentiable. Its gradient is the unit vector from
the metric projection to the given point. Write
$u=\nabla d_1(x)$, $v=\nabla d_2(y)$ and $\theta=\Theta(x,y)$.
Then $d_1(x)=\cos\theta$ and $d_2(y)=\sin\theta$ on $\Gamma$.
The outer unit normal of $P$ is the gradient of the distance from
$A\times C$ at $(x,y)$, hence
\[
 \nu_P(x,y)=(u\cos\theta,v\sin\theta).
\]
Moreover,
\[
 \nabla\Theta(x,y)
 =\frac{(-d_2(y)u,d_1(x)v)}{d_1(x)^2+d_2(y)^2}
 =(-u\sin\theta,v\cos\theta).
\]
This vector has norm one and is orthogonal to $\nu_P(x,y)$.
Consequently the tangential gradient of $\Theta$ on $\Gamma$
has norm one. The coarea formula yields
\[
 \int_\Gamma f(\nu_P)\,\mathrm d\mathcal H^{d-1}
 =\int_0^{\pi/2}\int_{\Gamma\cap\Theta^{-1}(\{\theta\})}
       f(\nu_P)\,\mathrm d\mathcal H^{d-2}\,\mathrm d\theta .
\]
For $0<\theta<\pi/2$ the level set in this integral is
\[
 \partial(A+\cos\theta B_n)\times\partial(C+\sin\theta B_m).
\]
The two factors lie in orthogonal coordinate spaces. Accordingly,
the restriction of $\mathcal H^{d-2}$ to their product is the
product of the restrictions of $\mathcal H^{n-1}$ and
$\mathcal H^{m-1}$ to the respective boundaries. The outer normals
of the two parallel bodies at $x$ and $y$ are $u$ and $v$.
The definition of the surface area measure and Fubini's theorem
therefore give
\[
\begin{aligned}
 \int_\Gamma f(\nu_P)\,\mathrm d\mathcal H^{d-1}
 &=\int_0^{\pi/2}\int_{\mathbb{S}^{n-1}}\int_{\mathbb{S}^{m-1}}
                 f(u\cos\theta,v\sin\theta)\\
 &\quad{}\times S_{m-1}(C+\sin\theta B_m,\mathrm dv)\,
              S_{n-1}(A+\cos\theta B_n,\mathrm du)\,\mathrm d\theta .
\end{aligned}
\]

The remaining parts of $\partial P$ are $A\times\partial(C+B_m)$
and $\partial(A+B_n)\times C$. Subtracting the metric projection
onto $A\times C$ from the boundary point gives the outer unit
normal $(0,v)$ on the first part and $(u,0)$ on the second, where
$v$ and $u$ are the respective outer unit normals of $C+B_m$ and
$A+B_n$. Their contributions are
\[
 |A|_n\int_{\mathbb{S}^{m-1}} f(0,v)\,S_{m-1}(C+B_m,\mathrm dv),
 \qquad
 |C|_m\int_{\mathbb{S}^{n-1}} f(u,0)\,S_{n-1}(A+B_n,\mathrm du).
\]
The first term is homogeneous of degree $n$ in the $s_i$ and the
second of degree $m$ in the $t_r$. If the corresponding list is
empty, the volume factor is zero. Since $j<n$ and $\ell<m$,
neither term contributes to the coefficient in question.

\emph{Comparison of coefficients.}
By multilinearity the coefficient of $s_1\cdots s_j$ in
$S_{n-1}(A+\cos\theta B_n,\cdot)$ is
\[
 \frac{(n-1)!}{(n-1-j)!}(\cos\theta)^{n-1-j}\nu_1.
\]
Indeed, the $j$ distinct parameters occupy $j$ different arguments
and each of the other $n-1-j$ arguments contributes a factor
$\cos\theta$. Similarly the coefficient of $t_1\cdots t_\ell$ in
$S_{m-1}(C+\sin\theta B_m,\cdot)$ is
\[
 \frac{(m-1)!}{(m-1-\ell)!}(\sin\theta)^{m-1-\ell}\nu_2.
\]
These two expansions involve disjoint sets of parameters. Their
product gives the required coefficient under the integral over
$\theta$, since both expansions are finite. Comparing with the
first computation and dividing by $j!\,\ell!$ proves \eqref{prod}.

\emph{The support.}
The angular density in \eqref{prod} is strictly positive on
$(0,\pi/2)$, so the support of the angular measure is $[0,\pi/2]$.
Both $\nu_1$ and $\nu_2$ have positive mass, since their arguments
have interior in the respective spaces. By \eqref{prod}, $\supp\mu$
is the image of
\[
 \supp\nu_1\times\supp\nu_2\times[0,\pi/2]
\]
under the continuous map $(u,v,\theta)\mapsto(u\cos\theta,v\sin\theta)$.
Indeed, this image is compact, and the inverse image of every open
neighborhood of one of its points has positive product measure.
The image equals $(E_1\times E_2)\cap\mathbb{S}^{d-1}$, since for
$(x,y)$ in this set we can choose $\cos\theta=\|x\|$ and
$\sin\theta=\|y\|$. If one component is zero, the corresponding
unit vector may be chosen arbitrarily in the respective support.
For $\ell=0$ we have $\supp\nu_2=\mathbb{S}^{m-1}$, whence
$E_2=\R^m$. This proves the last assertion.
\end{proof}

\begin{proof}[Proof of Proposition~\ref{criterion}]
Put $\ell=n-j$. By the mixed-volume identities preceding
Lemma~\ref{propag}, equality in \eqref{aco} is equivalent to
$W(X[n])=W(Y[n])$, where $X=\Delta K$ and $Y=K\times K$.
By Lemma~\ref{propag} and the integral representation of mixed
volumes, this is equivalent to
\[
 0=W(Y,B_{2n}[n-1])-W(X,B_{2n}[n-1])
   =\frac{1}{2n}\int_{\mathbb{S}^{2n-1}}(h_Y-h_X)\,\mathrm d\mu ,
\]
where
\[
 \mu=S(\imath_1L[j],\imath_2M[\ell],B_{2n}[n-1];\cdot).
\]
Apply Lemma~\ref{product-lemma} with $m=n$, $j$ copies of $L$
and $\ell$ copies of $M$. The two measures in the coordinate
spaces are $S_j(L,\cdot)$ and $S_\ell(M,\cdot)$. It follows that
\[
 \supp\mu=
 \bigl(\mathcal N_\ell(L)\times\mathcal N_j(M)\bigr)
       \cap\mathbb{S}^{2n-1}.
\]
For $(u,v)\in\R^n\times\R^n$ we have
\[
 (h_Y-h_X)(u,v)=h_K(u)+h_K(v)-h_K(u+v)\ge0 .
\]
This continuous function has integral zero precisely when it
vanishes on $\supp\mu$. By positive homogeneity this is equivalent
to its vanishing on all of $\mathcal N_\ell(L)\times\mathcal N_j(M)$.
The equivalence \eqref{add} now gives \eqref{inc}.
\end{proof}

\begin{remark}\label{polarized}
The same criterion applies to \cite[Theorem~4.1, (8)]{ACO} with
lists $L_1,\ldots,L_j$ and $M_1,\ldots,M_{n-j}$ of convex bodies
in $\R^n$ in place of repeated copies of $L$ and $M$.
The two sets of directions in \eqref{inc} are then the nonnegative
multiples of the vectors in the respective supports of
\[
 S(L_1,\ldots,L_j,B_n[n-j-1];\cdot),\qquad
 S(M_1,\ldots,M_{n-j},B_n[j-1];\cdot).
\]
Indeed, the mixed-volume identities for $X$ and $Y$ follow by
multilinearity, the proof of Lemma~\ref{propag} applies with the
two fixed lists, and Lemma~\ref{product-lemma} gives the required
support formula directly.
\end{remark}

\section{Decomposition of a direction}\label{sec:split}

To apply the intersection criterion \eqref{inc} repeatedly, we shall
need to write each $u\in\mathcal N_{ka}(K)$ as a sum of $k$ vectors
in $\mathcal N_a(K)$ when $ka<n$. We prove the assertion for possibly
different indices. The proof reduces the choice of two summands to
the choice of a pair of opposite directions in the supports of two
area measures of an auxiliary convex body.

For a convex body $K\subset\R^n$ and $z\in K$, the normal cone at
$z$ is
\[
 N_K(z)=\{w\in\R^n:\langle w,p-z\rangle\le0
                              \text{ for every }p\in K\}.
\]
It is pointed, that is, $N_K(z)\cap(-N_K(z))=\{0\}$, since $K$
has interior. For $u\ne0$, choose $z\in K^u$. The \emph{touching
cone} $T_K(u)$ is the smallest face of $N_K(z)$ containing $u$.
To see that this definition is independent of $z$, let $z,z'\in K^u$.
The intersection of their normal cones is
$N_K(z)\cap(z'-z)^\perp$, a face of both cones containing $u$.
Since a face of a face is a face, the smallest face containing $u$
is the same for either choice of $z$. We put $T_K(0)=\{0\}$.
We recall that a point belongs to the relative interior of its
smallest face. Moreover, a face of a closed convex set in finite
dimensions is closed, being the intersection of that set with the
affine hull of the face.

For $1\le a<n$, a unit vector $u$ is $(a-1)$-extreme in Schneider's terminology
if it cannot be written as a sum of $a+1$ linearly independent
vectors in $N_K(z)$, where $z\in K^u$. This condition is equivalent
to $\dim T_K(u)\le a$. Indeed, all summands in any such decomposition
belong to $T_K(u)$, since it is a face. Conversely, if
$\dim T_K(u)\ge a+1$, intersect $T_K(u)$ with the hyperplane
$\{w:\langle w,u\rangle=1\}$. The section has dimension at least
$a$ and contains $u$ in its relative interior. It therefore contains
an $a$-simplex with centroid $u$. Its vertices are linearly independent,
since they are affinely independent and have scalar product one
with $u$. Dividing them by $a+1$ gives the required summands.
Schneider's support theorem \cite[Theorem~4.5.3]{Sch} thus gives
\begin{equation}\label{schsup}
 \mathcal N_a(K)
 =\overline{\{u\in\R^n:\dim T_K(u)\le a\}},
 \qquad 1\le a<n .
\end{equation}

\begin{lemma}\label{split}
Let $K\subset\R^n$ be a convex body and $a_1,\ldots,a_k$ positive
integers with $a_1+\cdots+a_k<n$. For every
$u\in\mathcal N_{a_1+\cdots+a_k}(K)$ there exist
$u_i\in\mathcal N_{a_i}(K)$, $1\le i\le k$, such that
\[
 u=u_1+\cdots+u_k,\qquad
 h_K(u)=h_K(u_1)+\cdots+h_K(u_k).
\]
In particular, the summands belong to a common normal cone of $K$.
\end{lemma}

\begin{proof}
We first consider two summands and write $a=a_1$, $b=a_2$.
The assertion is immediate for $u=0$. Suppose initially that
$u\ne0$ and that
\[
 C=T_K(u),\qquad d=\dim C\le a+b.
\]
Fix $p\in K^u$. Since $C$ is a face of $N_K(p)$, the smallest
face of $C$ containing any $x\in C$ is $T_K(x)$. Also,
$h_K(x)=\langle p,x\rangle$ on $C$. Thus it suffices to find
$x,y\in C$ with $x+y=u$, $x\in\mathcal N_a(K)$ and
$y\in\mathcal N_b(K)$.

If $d\le a$ we take $x=u$, $y=0$, by \eqref{schsup}. If $d\le b$
we may similarly take $x=0$, $y=u$. Hence we may assume that
$d>\max\{a,b\}$. For $d=2$ the closed pointed cone $C$ is generated
by its two boundary rays. Writing $u$ as a sum of vectors on these
rays gives the assertion by \eqref{schsup}, since each ray is a
one-dimensional face of $C$. We may therefore assume that $d\ge3$.

\emph{Representation of the touching cone.}
We take $u$ as the direction of the last coordinate. In the space
$H=(\operatorname{span}C)\cap u^\perp$ of dimension $m=d-1$, put
\[
 f(w)=\min\{t\in\R:w+tu\in C\},\qquad w\in H .
\]
For large positive $t$ we have $u+w/t\in C$ since
$u\in\operatorname{relint}C$. Thus the set in the minimum is
nonempty. If it were unbounded below, dividing $w+tu$ by $|t|$
along a sequence with $t\to-\infty$ would give $-u\in C$ by
closedness, contrary to pointedness. Hence the minimum exists.
Addition and multiplication by nonnegative scalars in $C$ show
that $f$ is sublinear. By \cite[Theorem~1.7.1]{Sch}, $f$ is the
support function of a nonempty compact convex set $L\subset H$.
Since $u\in C$, we obtain
\begin{equation}\label{cone-graph}
 C=\{w+tu:w\in H,\ t\ge h_L(w)\}.
\end{equation}
For $w\ne0$ we have $h_L(w)+h_L(-w)>0$, since otherwise
$w+h_L(w)u$ and its negative would both belong to $C$. Thus $L$
has interior in $H$. All normal cones and area measures of $L$
below are taken in $H$.

Define the continuous map
\[
 G\colon H\longrightarrow C,\qquad G(w)=w+h_L(w)u .
\]
For each unit vector $v\in H$ we have
\[
 G(v)+G(-v)=\bigl(h_L(v)+h_L(-v)\bigr)u .
\]
Consequently, it suffices to choose $v$ so that $G(v)\in\mathcal N_a(K)$
and $G(-v)\in\mathcal N_b(K)$.

\emph{Touching cones and supports of area measures.}
We claim that
\begin{equation}\label{graph-touching}
 \dim T_K(G(w))=\dim T_L(w),\qquad w\in H .
\end{equation}
Fix $w\in H$ and choose $z\in L^w$. By \eqref{cone-graph} the
linear functional $q+tu\mapsto t-\langle q,z\rangle$, $q\in H$,
is nonnegative on $C$. Its zero set in $C$ is the exposed face
\[
 \{q+\langle q,z\rangle u:q\in N_L(z)\}.
\]
Indeed, for $q+tu\in C$ we have $t\ge h_L(q)\ge\langle q,z\rangle$,
and equality in the second inequality means precisely that
$q\in N_L(z)$. The linear map $q\mapsto q+\langle q,z\rangle u$
maps $N_L(z)$ bijectively onto this face, with inverse given by
orthogonal projection onto $H$. It takes $w$ to $G(w)$ and
$T_L(w)$ to a face containing $G(w)$ in its relative interior.
Since a face of a face is a face, the image of $T_L(w)$ is a
face of $C$ and hence of $N_K(p)$. It must therefore equal
$T_K(G(w))$, proving \eqref{graph-touching}.

We deduce that, for $1\le c\le m$,
\begin{equation}\label{graph-support}
 v\in\supp S_{m-c}(L,\cdot)
 \quad\Longrightarrow\quad G(v)\in\mathcal N_c(K).
\end{equation}
For $c<m$, apply \eqref{schsup} in $H$ to obtain vectors
$v_i\to v$ with $\dim T_L(v_i)\le c$. By \eqref{graph-touching}
and \eqref{schsup} in $\R^n$, each $G(v_i)$ belongs to
$\mathcal N_c(K)$. The assertion follows by continuity of $G$
and closedness of $\mathcal N_c(K)$. For $c=m$ the bound
$\dim T_L(v)\le m$ holds for every $v\in H$, so the conclusion
follows directly from \eqref{graph-touching} and \eqref{schsup}.

\emph{Choice of the two opposite directions.}
Identify $H$ isometrically with $\R^m$. To find a single $v$
satisfying the two support conditions, consider on $\mathbb{S}^{m-1}$
the mixed area measure
\[
 \mu=S\bigl(L[m-a],(-L)[m-b],B_m[a+b-d];\cdot\bigr).
\]
The three multiplicities are nonnegative since
$\max\{a,b\}<d\le a+b$, and their sum is $2m-d=m-1$.
Moreover,
\[
 \mu(\mathbb{S}^{m-1})
 =mV_m\bigl(B_m,L[m-a],(-L)[m-b],B_m[a+b-d]\bigr)>0
\]
since all arguments have interior in $H$.

We apply the support inclusion recalled before Lemma~\ref{propag}
twice. Replacing the $m-b$ copies of $-L$ by unit balls gives
\[
 \supp\mu\subseteq
 \supp S(L[m-a],B_m[a-1];\cdot)=\supp S_{m-a}(L,\cdot).
\]
Replacing instead the $m-a$ copies of $L$ by unit balls gives
\[
 \supp\mu\subseteq
 \supp S((-L)[m-b],B_m[b-1];\cdot)=\supp S_{m-b}(-L,\cdot).
\]
Here $S_0$ is the surface area measure of the unit ball.
Choose $v\in\supp\mu$. By covariance of area measures under
reflection in the origin, we have
\[
 v\in\supp S_{m-a}(L,\cdot),\qquad
 -v\in\supp S_{m-b}(L,\cdot).
\]
Applying \eqref{graph-support} separately at $v$ and $-v$ gives
$G(v)\in\mathcal N_a(K)$ and $G(-v)\in\mathcal N_b(K)$.
The approximating sequences at $v$ and $-v$ in the proof of
\eqref{graph-support} may thus be chosen independently. Put
\[
 x=\frac{G(v)}{h_L(v)+h_L(-v)},\qquad
 y=\frac{G(-v)}{h_L(v)+h_L(-v)} .
\]
By invariance under positive dilations, $x\in\mathcal N_a(K)$ and
$y\in\mathcal N_b(K)$. Both belong to $C$ and $x+y=u$. Hence
$h_K(x)+h_K(y)=\langle p,u\rangle=h_K(u)$.

\emph{Passage to the closure.}
Let now $u\in\mathcal N_{a+b}(K)$. By \eqref{schsup}, there are
$u_i\to u$ with $\dim T_K(u_i)\le a+b$. By the preceding argument
we may write $u_i=x_i+y_i$ with $x_i\in\mathcal N_a(K)$,
$y_i\in\mathcal N_b(K)$ and $h_K(x_i)+h_K(y_i)=h_K(u_i)$.
Translating $K$ adds a linear function to $h_K$ and leaves
this identity and all normal cones invariant. We may thus assume
that $rB_n\subseteq K\subseteq RB_n$ for some $0<r\le R$. Then
\[
 r(\|x_i\|+\|y_i\|)\le h_K(x_i)+h_K(y_i)
                   = h_K(u_i)\le R\|u_i\|.
\]
Passing to a common subsequence we obtain limits $x$ and $y$ in
the closed sets $\mathcal N_a(K)$ and $\mathcal N_b(K)$, respectively.
By continuity, $x+y=u$ and $h_K(x)+h_K(y)=h_K(u)$.

\emph{Several summands.}
The assertion is immediate for $k=1$. For $k\ge3$, apply the
two-summand assertion with $a=a_1$ and $b=a_2+\cdots+a_k$.
This gives $u=u_1+w$ with $u_1\in\mathcal N_{a_1}(K)$,
$w\in\mathcal N_{a_2+\cdots+a_k}(K)$ and
$h_K(u)=h_K(u_1)+h_K(w)$. Applying the induction hypothesis to
$w$ gives
\[
 w=\sum_{i=2}^k u_i,\qquad h_K(w)=\sum_{i=2}^k h_K(u_i),
 \qquad u_i\in\mathcal N_{a_i}(K).
\]
Substitution proves both identities in the lemma. By \eqref{add}
we have $K^u=\bigcap_{i=1}^k K^{u_i}$, so for every $p\in K^u$
all the summands belong to $N_K(p)$.
\end{proof}

\section{Simultaneous intersection of exposed faces}\label{sec:lift}

The proof of Theorem~\ref{three} requires the following implication.
Let $K,Q\subset\R^n$ be convex bodies, let $a\ge1$ and $k\ge2$ be
integers with $ka\le n$, and fix $u_1,\ldots,u_k\in\R^n$. Suppose that
\[
 K^{u_i}\cap K^w\ne\varnothing
 \qquad(1\le i\le k,\ w\in\mathcal N_{n-a}(Q)).
\]
For a given $w$ the points of intersection may depend on $i$.
Lemma~\ref{intersection} shows that for each $v\in\mathcal N_{n-ka}(Q)$
we can choose a single point in $K^v$ common to all $k$ faces, that is,
\[
 K^{u_1}\cap\cdots\cap K^{u_k}\cap K^v\ne\varnothing
 \qquad(v\in\mathcal N_{n-ka}(Q)).
\]
When $ka=n$, only $v=0$ remains, so the conclusion is that the
$k$ prescribed faces have a common point.

For $ka<n$ the two sets of unit directions are the supports of
\[
 S(Q[a],B_n[n-1-a];\cdot)
 \quad\text{and}\quad
 S(Q[ka],B_n[n-1-ka];\cdot),
\]
respectively. The second support is contained in the first by
\cite[Lemma~7.6.15]{Sch}. Thus the change from $n-a$ to $n-ka$
amounts to using the list of $a$ copies of $Q$ once for each
of the $k$ faces. For the application in Proposition~\ref{divisor}
we allow the $a$ bodies in this list to be different.

To see why the next lemma is needed, fix $v\in\mathcal N_{n-ka}(Q)$.
If the $k$ sets $K^{u_i}\cap K^v$ had no common point, their
Cartesian product could be strictly separated from the diagonal
of $(\R^n)^k$. The components $e_1,\ldots,e_k$ of a separating
normal would satisfy $\sum_i e_i=0$. We shall use the hypothesis
at directions $p_i\in\mathcal N_{n-a}(Q)$ close to $v$ such that
$p_{i+1}-p_i=t e_i$ for a common $t>0$, with $p_{k+1}=p_1$.
For $x_i\in K^{u_i}\cap K^{p_i}$ we then have
$t\langle e_i,x_i\rangle\le h_K(p_{i+1})-h_K(p_i)$.
The sum of the right sides is zero, which will contradict strict
separation as the $p_i$ tend to $v$.
Lemma~\ref{shifts} supplies these directions by taking
$s_i=\sum_{\ell<i}e_\ell$ and $p_i=w+ts_i$.

\begin{lemma}\label{shifts}
Let $1\le a<n$, $k\ge2$ and $ka\le n$. For convex bodies
$M_1,\ldots,M_a$ in $\R^n$ put
\[
 E=\{0\}\cup\{tu:t>0,\ u\in\supp S(M_1,\ldots,M_a,B_n[n-1-a];\cdot)\}.
\]
Given $s_1,\ldots,s_k\in\R^n$, there are $w\in\R^n$, $t>0$ with
$w+ts_i\in E$ for all $i$. If $ka<n$, the points $w+ts_i$
can be chosen to converge simultaneously to any prescribed vector
$v$ in the support of
\begin{equation}\label{repeated}
 S(M_1[k],\ldots,M_a[k],B_n[n-1-ka];\cdot)
\end{equation}
or any nonnegative multiple of such a vector.
\end{lemma}

\begin{proof}
We first show how the transpose of a linear embedding acts on
the directions in the support of a mixed area measure.
Let $G\colon\R^n\to\R^d$ be injective and linear, $d\ge n$, and let
$\sigma$ be a mixed area measure in $\R^d$ whose first $a$ arguments
are $GM_1,\ldots,GM_a$. We claim that
\begin{equation}\label{graphproj}
 z\in\supp\sigma\quad\Longrightarrow\quad G^{\mathsf T}z\in E .
\end{equation}
If $d>n$, extend $G$ to an invertible linear map
$F\colon\R^d\to\R^d$ by requiring $F(x,0)=Gx$ for $x\in\R^n$.
If $d=n$, take $F=G$.
Let $\widetilde\sigma$ be obtained by applying $F^{-1}$ to each
argument of $\sigma$. For every nonempty compact convex set
$Q\subseteq\R^d$, covariance of mixed volumes gives
\[
 \int_{\mathbb{S}^{d-1}} h_Q\,\mathrm d\widetilde\sigma
 =|\det F|^{-1}\int_{\mathbb{S}^{d-1}}h_Q(F^{\mathsf T}z)\,
                                     \sigma(\mathrm dz).
\]
Indeed, applying $F$ to all $d$ arguments restores the original
arguments of $\sigma$ and replaces $Q$ by $FQ$, with
$h_{FQ}(z)=h_Q(F^{\mathsf T}z)$. By positive homogeneity and the
density of differences of support functions in the continuous
functions on the sphere \cite[Lemma~1.7.8]{Sch}, $\widetilde\sigma$
is the image of the measure
$\|F^{\mathsf T}z\|\,\sigma(\mathrm dz)/|\det F|$ under
$z\mapsto F^{\mathsf T}z/\|F^{\mathsf T}z\|$. The weight is
strictly positive. Hence, for $z\in\supp\sigma$,
\[
 w=\frac{F^{\mathsf T}z}{\|F^{\mathsf T}z\|}
 \in\supp\widetilde\sigma .
\]

Replacing the last $d-1-a$ arguments of $\widetilde\sigma$ by unit
balls enlarges its support by \cite[Lemma~7.6.15]{Sch}.
If $d=n$, this gives $w\in E$. If $d>n$, it gives
\[
 w\in\supp S(M_1\times\{0\},\ldots,M_a\times\{0\},
                         B_d[d-1-a];\cdot).
\]
Apply the last assertion of Lemma~\ref{product-lemma} with
$m=d-n$, $j=a$, first list $M_1,\ldots,M_a$ and empty second list.
It yields $\pi w\in E$, where $\pi(x,y)=x$. Taking $\pi$ to be
the identity for $d=n$, we have in both cases
\[
 G^{\mathsf T}z=\pi F^{\mathsf T}z=\|F^{\mathsf T}z\|\,\pi w\in E ,
\]
since $E$ is invariant under positive dilations. This includes
$\pi w=0$ and proves \eqref{graphproj}.

We now choose the embedding so that its transpose produces the
required translations. For each
$i=1,\ldots,k$ consider the graph of the linear functional with
vector $s_i$, that is, the map
\[
 G_i:\R^n\longrightarrow\R^{n+1},\qquad
 G_i x=(x,\langle s_i,x\rangle).
\]
In $\R^{n+1}$ take the mixed area measure with the $k$ lists
$G_iM_1,\ldots,G_iM_a$ and $n-ka$ copies of $B_{n+1}$.
Its support contains a unit vector $(w,t)$ with $t>0$.
Indeed, integration of $t_+=\max\{t,0\}$ amounts to testing by the
vertical segment from zero to the last coordinate vector. By the
subspace formula \cite[Theorem~5.3.1]{Sch} the integral equals
the mixed volume of the horizontal projections of the $n$ entries,
which is positive since they all have interior in $\R^n$.

Apply \eqref{graphproj} to each of the $k$ lists. We obtain
$G_i^{\mathsf T}(w,t)=w+ts_i\in E$ for all $i$.

It remains to prescribe the limit when $ka<n$. The case $v=0$
follows by scaling. For $v\ne0$ take $\|v\|=1$ by homogeneity.
For small $\eta>0$ define invertible maps on $\R^n$ by
\[
             T_i x=x+\eta\langle s_i,x\rangle v .
\]
Consider the measures
\[
 S\big((T_i M_1,\ldots,T_i M_a)_{i=1}^{k},B_n[n-1-ka];\cdot\big).
\]
They converge weakly to \eqref{repeated}. Each open neighborhood
of $v$ has positive limiting measure and therefore positive measure
for all sufficiently small $\eta$. Taking successively smaller
neighborhoods yields $\eta_m\downarrow0$ and support directions
$w_m\to v$ for the corresponding measures. With $T_i$ taken at $\eta=\eta_m$,
\eqref{graphproj} gives for every $i$
\[
       T_i^{\mathsf T}w_m=w_m+\eta_m\langle v,w_m\rangle s_i\in E .
\]
The common coefficient of $s_i$ is positive for large $m$ and
tends to zero. This proves the assertion.
\end{proof}

We now prove the implication stated at the beginning of this
section with arbitrary nonempty compact convex sets $F_i\subseteq K$
in place of $K^{u_i}$. We express the hypothesis in terms of support
functions, since $F_i$ meets $K^w$ exactly when $h_{F_i}(w)=h_K(w)$.

\begin{lemma}\label{intersection}
Let $K\subset\R^n$ be a convex body, and let $a,k,M_1,\ldots,M_a$
and $E$ be as in Lemma~\ref{shifts}. Suppose that the nonempty
compact convex sets $F_i\subseteq K$, $1\le i\le k$, satisfy
\begin{equation}\label{touch}
                     h_{F_i}=h_K\quad\text{on }E .
\end{equation}
Then $\bigcap_i F_i\ne\varnothing$. If $ka<n$ and $v$ is a
nonnegative multiple of a direction in the support of \eqref{repeated},
then $K^v\cap\bigcap_i F_i\ne\varnothing$. In particular, when
all $M_i$ equal $M$, one has for $ka\le n$
\begin{equation}\label{multiple}
             K^v\cap\bigcap_{i=1}^k F_i\ne\varnothing
             \qquad(v\in\mathcal N_{n-ka}(M)).
\end{equation}
\end{lemma}
\begin{proof}
For the first assertion set $v=0$. Otherwise take $v$ as in the
second assertion. The sets $F_i\cap K^v$ are nonempty. Indeed the
support inclusion of Section~\ref{sec:faces} gives $v\in E$, and
\eqref{touch} applies. When all $M_i$ equal $M$, the support of
\eqref{repeated} is precisely the set of unit vectors in
$\mathcal N_{n-ka}(M)$ for $ka<n$. For $ka=n$ use $K^0=K$.
Suppose that the sets $F_i\cap K^v$ have no common point. Their
Cartesian product is then disjoint
from the diagonal of $(\R^n)^k$. Orthogonally project this compact
convex product onto the orthogonal complement of the diagonal.
Its nearest point to the origin gives vectors $e_i\in\R^n$ with
\begin{equation}\label{sep}
 \sum_{i=1}^k e_i=0,\qquad
 \sum_{i=1}^k\langle e_i,x_i\rangle>0
       \quad\text{whenever }x_i\in F_i\cap K^v .
\end{equation}
Indeed, the scalar product with the nearest point is bounded below
by its squared norm on the projected product.

Put $s_1=0$ and $s_{i+1}=s_i+e_i$, so $s_{k+1}=s_1$.
By Lemma~\ref{shifts} choose $w_m\in\R^n$ and $t_m>0$ such that
\[
 p_{i,m}=w_m+t_m s_i\in E,\qquad p_{i,m}\longrightarrow v
 \quad(1\le i\le k).
\]
For $v=0$ it suffices to multiply one choice of $w,t$ by $1/m$.
Put $p_{k+1,m}=p_{1,m}$. For each $i,m$ choose
$x_{i,m}\in F_i$ maximizing $\langle p_{i,m},\cdot\rangle$ on
$F_i$. By \eqref{touch} this maximum equals $h_K(p_{i,m})$. Hence
\[
 t_m\langle e_i,x_{i,m}\rangle
 =\langle p_{i+1,m}-p_{i,m},x_{i,m}\rangle
 \le h_K(p_{i+1,m})-h_K(p_{i,m}).
\]
Summing over $i$ and dividing by $t_m>0$ gives
$\sum_i\langle e_i,x_{i,m}\rangle\le0$ for every $m$.
By compactness we may pass to a common subsequence along which
$x_{i,m}\to x_i\in F_i$ for all $i$. Passing to the limit in
$\langle p_{i,m},x_{i,m}\rangle=h_K(p_{i,m})$ gives
$\langle v,x_i\rangle=h_K(v)$, so $x_i\in F_i\cap K^v$.
But $\sum_i\langle e_i,x_i\rangle\le0$, contrary to \eqref{sep}.
\end{proof}

\section{Successive divisions and the proof of Theorem~\ref{three}}\label{sec:division}

We keep $K$ fixed and change the sets of directions in \eqref{inc}.
The reason for seeking a condition with both sets determined by a
single body $P$ is that Proposition~\ref{criterion} will then give
equality in \eqref{aco} for the triple $(K,P,P)$. The mixed volume
involving the reflection of $P$ can now be estimated by the classical
Godbersen inequality. As we shall see, this leaves equality in
Minkowski's first inequality for $K$ and $P$.

\begin{proof}[Proof of Theorem~\ref{three}]
Suppose that equality holds in \eqref{aco}. Put
$a=\min\{j,n-j\}$ and take $(P,Q)=(L,M)$ if $n-j\le j$ and
$(P,Q)=(M,L)$ otherwise. By Proposition~\ref{criterion},
\[
 K^u\cap K^v\ne\varnothing
 \qquad(u\in\mathcal N_a(P),\ v\in\mathcal N_{n-a}(Q)).
\]
For fixed $u\in\mathcal N_a(P)$, this is precisely the hypothesis
$h_{K^u}=h_K$ on $\mathcal N_{n-a}(Q)$ of Lemma~\ref{intersection}.
Indeed, the maximum $h_{K^u}(v)=\max_{x\in K^u}\langle x,v\rangle$
is attained and equals $h_K(v)$ exactly when $K^u$ contains a
point of $K^v$.

\emph{Reduction of the smaller index.}
Divide $n$ by $a$, writing
\[
 n=ka+r,\qquad k\ge2,\qquad 0\le r<a.
\]
We can prescribe $k$ directions from $\mathcal N_a(P)$
simultaneously if we restrict the direction associated with $Q$
to $\mathcal N_r(Q)$. Indeed, given
$u_1,\ldots,u_k\in\mathcal N_a(P)$, apply Lemma~\ref{intersection}
with $F_i=K^{u_i}$ and $M_1=\cdots=M_a=Q$. Since
$E=\mathcal N_{n-a}(Q)$, the agreement of support functions
established above is precisely \eqref{touch}. By \eqref{multiple},
\begin{equation}\label{jointfaces}
 K^{u_1}\cap\cdots\cap K^{u_k}\cap K^v\ne\varnothing
                    \qquad(v\in\mathcal N_r(Q)).
\end{equation}

Suppose first that $r>0$. Since $ka=n-r<n$, Lemma~\ref{split}
applied to $P$ with $k$ indices equal to $a$ writes each
$w\in\mathcal N_{n-r}(P)$ as $w=u_1+\cdots+u_k$ with
$u_i\in\mathcal N_a(P)$. It is \eqref{jointfaces} that supplies
a common maximizing point for these directions on $K$.
Thus $K^w=\bigcap_i K^{u_i}$ by \eqref{add}, and
\[
 K^v\cap K^w\ne\varnothing
 \qquad(v\in\mathcal N_r(Q),\ w\in\mathcal N_{n-r}(P)).
\]
This is the initial intersection condition with $(a,P,Q)$ replaced
by $(r,Q,P)$. We now divide $n$ by $r$. At each repetition the
dividend is $n$ and the positive divisor strictly decreases, so
after finitely many steps the remainder is zero.

\emph{The last division.}
We now have $n=ka$. Since $\mathcal N_0(Q)=\{0\}$ and $K^0=K$,
\eqref{jointfaces} asserts that any $k$ faces with directions in
$\mathcal N_a(P)$ have a common point. We retain the first direction
$u_1=u$ and combine the other $k-1$ directions. Indeed,
$(k-1)a=n-a<n$, so Lemma~\ref{split} gives, for every
$w\in\mathcal N_{n-a}(P)$, a representation
$w=u_2+\cdots+u_k$ with $u_i\in\mathcal N_a(P)$. Applying
\eqref{add} to these $k-1$ directions gives
\[
 K^u\cap K^w\ne\varnothing
 \qquad(u\in\mathcal N_a(P),\ w\in\mathcal N_{n-a}(P)).
\]

\emph{Return to mixed volumes.}
The last condition is exactly \eqref{inc} for the triple $(K,P,P)$
at index $n-a$, since the two subscripts in \eqref{inc} are then
$n-(n-a)=a$ and $n-a$. Put $v_i=V(K[n-i],P[i])$ for $0\le i\le n$.
The converse implication in Proposition~\ref{criterion} and the
identity $\binom{n}{n-a}=\binom na$ give the equality in the chain
\[
 |K|\,|P|\le v_1v_{n-1}\le v_av_{n-a}
 =\frac{|K|}{\binom na}V(P[n-a],-P[a])\le |K|\,|P|.
\]
The first inequality follows by multiplying \eqref{eq:minkfirst}
for $K$ and $P$. For the second, the Alexandrov--Fenchel inequality
implies that the quotients $v_{i+1}/v_i$ are nonincreasing. Since
$a\le n/2$, we have
\[
 \frac{v_{i+1}}{v_i}\ge\frac{v_{n-i}}{v_{n-i-1}}
 \quad(1\le i<a),
\]
and hence $v_iv_{n-i}\le v_{i+1}v_{n-i-1}$ in this range.
The last inequality is \eqref{eq:twobodyineq} at index $a$ with
both bodies equal to $P$. Thus equality holds throughout. As in
the proof following \eqref{eq:minkfirst}, equality in the first
inequality implies that $K$ and $P$ are homothetic.

Since $P$ is either $L$ or $M$, translation invariance and
homogeneity allow us to put $K=L$ or $K=M$ in the original
equality \eqref{aco}, with the original index $j$. Cancelling
$|L|$ or $|M|$, respectively, gives in either case
\[
 V(L[j],-M[n-j])=\binom nj V(L[j],M[n-j]).
\]
Reflecting all arguments on the left gives $\delta_j(L,M)=0$.
By the equality assertion of Theorem~\ref{main}, proved in
Section~\ref{sec:eq}, $L$ and $M$ are homothets of a common
simplex, and so is $K$. Conversely, for three homothets of a
simplex, translation invariance and homogeneity reduce \eqref{aco}
to the classical equality for that simplex.
\end{proof}

\section{Further equality problems}\label{sec:consequences}

\subsection{Inclusion and intersection}
In passing from \eqref{aco} to an inequality for nested bodies one
uses monotonicity in just one factor. For intersecting bodies there
are two such factors. Keeping track of them distinguishes the equality
conditions in the following assertions.

\begin{corollary}\label{nested}
Let $K,L,M\subset\R^n$ be convex bodies with $K\subseteq L$.
Equality in the inequality of \cite[Corollary~1.3]{ACO},
\begin{equation}\label{eq:coro10}
 \frac{V(L[j],-M[n-j])}{|L|}
 \le \binom{n}{j} \frac{V(K[j],M[n-j])}{|K|}
\end{equation}
holds precisely when $K=L$ is a simplex and $M$ is a homothet
of it.
\end{corollary}
\begin{proof}
By monotonicity, $V(K[n-j],L[j])\le |L|$. Thus equality in
\eqref{eq:coro10} requires equality both here and in \eqref{aco}.
By Theorem~\ref{three} the three bodies are homothetic simplices.
Writing $K=z+\lambda L$ gives $\lambda^{n-j}|L|=|L|$, hence
$\lambda=1$ and $K=L$ by inclusion. Conversely, these conditions
give equality in both steps.
\end{proof}

\begin{corollary}\label{intersectionrs}
Let $L,M\subset\R^n$ be convex bodies with nonempty intersection
$H=L\cap M$. In the chain
\begin{equation}\label{rschain}
 |H|V(L[j],-M[n-j])
 \le \binom{n}{j} V(H[n-j],L[j])V(H[j],M[n-j])
 \le \binom{n}{j} |L||M|
\end{equation}
of \cite[Corollary~3.1 and the subsequent inequality]{ACO}, the
following assertions hold.
\begin{enumerate}
\item If $H$ has interior, the first inequality is an equality
precisely when $L,M$ are homothets of a common simplex.
\item If $\dim H<n$, the first inequality is an equality precisely
when $\dim H<\max\{j,n-j\}$.
\item The two extreme members are equal precisely when $L=M$ is a simplex.
\end{enumerate}
\end{corollary}
\begin{proof}
If $H$ has interior, apply Theorem~\ref{three} with $K=H$.
For the converse, two homothets of a simplex are defined by
inequalities with the same $n+1$ outer facet normals. Taking the
smaller of the two offsets in each direction defines their
intersection, which is again a homothet when it has interior.

If $\dim H<n$, the first member of \eqref{rschain} vanishes.
For a convex body $D$ the mixed volume $V(H[i],D[n-i])$ is
positive precisely when $\dim H\ge i$ \cite[Theorem~5.1.8]{Sch}.
This proves the second assertion.

Equality of the extreme members requires $|H|>0$, since
$|L||M|>0$. By the first assertion $H,L,M$ are homothetic
simplices. The two positive factors in the middle member satisfy
$V(H[n-j],L[j])\le|L|$ and $V(H[j],M[n-j])\le|M|$. Both bounds
must be attained. As in Corollary~\ref{nested}, the first gives
$H=L$ and the second $H=M$. Conversely, if $L=M$ is a simplex,
both inequalities are equalities.
\end{proof}

\paragraph{Near equality for three centrally symmetric bodies.}\label{para:symmetric}
Theorem~\ref{three} suggests asking whether a quotient of the two
sides of \eqref{aco} close to one forces each body to be close to a
simplex. The answer is negative even with $K=L\cap M$.

Let $P$ and $Q$ be origin-symmetric convex bodies in complementary
orthogonal subspaces of dimensions $j$ and $n-j$, respectively.
For $0<t<1$ put
\[
 L=\conv(P\cup Q),\qquad M=\conv(tP\cup t^{-1}Q),\qquad K=L\cap M.
\]
Write $p,q$ for the norms with unit balls $P,Q$ on the two subspaces.
For points with components $x,y$ the inequalities defining $L$ and
$M$ are $p(x)+q(y)\le1$ and $p(x)/t+tq(y)\le1$, respectively. Thus
\[
 (1-t)(tP+Q)\subseteq K\subseteq tP+Q,\qquad
 t^{-j}|K|\longrightarrow |P|_j|Q|_{n-j} .
\]
Integrating the volumes of the sections of $L$ parallel to the
span of $Q$ gives
\[
 |L|=|P|_j|Q|_{n-j}\int_0^1 jr^{j-1}(1-r)^{n-j}\,\mathrm dr
     =\frac{|P|_j|Q|_{n-j}}{\binom nj},\qquad
 |M|=t^{2j-n}|L|.
\]
As $t\downarrow0$, $-tM$ converges to $Q$. The projection of $L$
onto the span of $P$ is $P$. Hence continuity and the mixed-volume
subspace formula give
\[
 t^{n-j} V(L[j],-M[n-j])\longrightarrow V(L[j],Q[n-j])=|L|.
\]
It follows that
\[
 \frac{|K|V(L[j],-M[n-j])}{\binom nj|L||M|}\longrightarrow1 .
\]
This is the quotient of the extreme members of \eqref{rschain}.
Indeed, the bounds for $|K|V(L[j],-M[n-j])$ in \eqref{aco}
and Corollary~\ref{nested} satisfy
\begin{align*}
 |K|V(L[j],-M[n-j])
 &\le \binom nj V(K[n-j],L[j])V(K[j],M[n-j])\\
 &\le \binom nj |L|V(K[j],M[n-j])\\
 &\le \binom nj |L||M|.
\end{align*}
Thus the quotient of the first member by either intermediate
member also tends to one.
Yet the three bodies have Banach--Mazur distance at least $n$
from a simplex by the argument at the beginning of
Section~\ref{sec:sharp}. In \eqref{aco} we may even prescribe their
volumes by independent positive dilations.

\subsection{Different bodies in the individual arguments}
There is a useful distinction between the roles of the two lists
in \cite[Theorem~4.1, (8)]{ACO}. Suppose the first list consists of
$j$ convex bodies $L_1,\ldots,L_j$ and the second consists of
$n-j$ copies of a convex body $M$, all in $\R^n$. For a convex
body $K\subset\R^n$ the inequality reads
\begin{equation}\label{mixaco}
 |K| V(L_1,\ldots,L_j,-M[n-j])
 \le\binom{n}{j} V(K[n-j],L_1,\ldots,L_j)V(K[j],M[n-j]).
\end{equation}

\begin{proposition}\label{divisor}
If $j$ divides $n$ or $n-1$, equality in \eqref{mixaco} holds precisely under
the following two conditions.
\begin{enumerate}
\item $K$ and $M$ are homothets of a common simplex $S$.
\item Every direction in
$\supp S(L_1,\ldots,L_j,B_n[n-j-1];\cdot)$ exposes a face of $S$
of dimension at least $j$.
\end{enumerate}
For arbitrary $j$, the second condition is necessary and sufficient
as soon as the first holds.
\end{proposition}
\begin{proof}
Let $E$ consist of zero and the positive multiples of the
directions in the second condition. By Remark~\ref{polarized},
equality in \eqref{mixaco} is equivalent to $h_{K^v}=h_K$ on
$E$ for every $v\in\mathcal N_j(M)$. Suppose that equality holds
and put $k=\lfloor n/j\rfloor$.

If $kj=n$, then $k\ge2$ and Lemma~\ref{intersection}, with $a=j$
and the list $L_1,\ldots,L_j$, shows that any $k$ such faces
intersect. Retain one direction in $\mathcal N_j(M)$. By
Lemma~\ref{split} every $w\in\mathcal N_{n-j}(M)$ is a
sum of $k-1$ directions in $\mathcal N_j(M)$. As in
Section~\ref{sec:division}, \eqref{add} gives \eqref{inc} for
$K,M,M$. Proposition~\ref{criterion} and Theorem~\ref{three}
give the first condition.

Suppose next that $kj=n-1$. The measure
\[
 \nu=S(L_1[k],\ldots,L_j[k];\cdot)
\]
is the surface area measure of a convex body $N$. Indeed,
$\int_{\mathbb{S}^{n-1}} u\,\nu(\mathrm du)=0$ by translation
invariance of mixed volumes. For every $v\ne0$, the integral
of $h_{[0,v]}$ against $\nu$ is positive by the projection
formula, since all the $L_i$ have interior. Thus $\nu$ is
concentrated on no great subsphere, and Minkowski's existence
theorem \cite[Theorem~8.2.2]{Sch} applies.

For $k\ge2$ the measure in \eqref{repeated} is now $\nu$. By
Lemma~\ref{intersection},
\[
 K^u\cap K^{v_1}\cap\cdots\cap K^{v_k}\ne\varnothing
 \qquad(u\in\mathcal N_1(N),\ v_i\in\mathcal N_j(M)).
\]
For $k=1$ this follows directly from $E=\mathcal N_1(N)$.
By Lemma~\ref{split} every $w\in\mathcal N_{n-1}(M)$
is a sum of $k$ such $v_i$. Hence $K^u\cap K^w\ne\varnothing$
by \eqref{add}. This is \eqref{inc} for $K,N,M$ with index $n-1$.
Proposition~\ref{criterion} and Theorem~\ref{three} again give
the first condition.

Suppose now that $K$ and $M$ are homothets of $S$.
For a simplex $S$, the normal fan is finite and
$\dim T_S(u)=n-\dim S^u$ for $u\ne0$. Thus \eqref{schsup} gives
$\mathcal N_j(S)=\{u:\dim(S^u)\ge n-j\}$.
Every $(n-j)$-face occurs as an exposed face in a direction of
$\mathcal N_j(S)$. A face of $S$ meets every
$(n-j)$-face precisely when it contains at least $j+1$ of the $n+1$
vertices. The result follows from Remark~\ref{polarized}.
\end{proof}

For $K=M$ this gives in particular a characterization in
\cite[Corollary~4.2]{ACO} when $j$ divides $n$ or $n-1$. An explicit special
case shows why the individual bodies $L_i$ must be allowed to differ.

\begin{proposition}\label{onefree}
Let $S$ be a simplex and $D$ a convex body. Translate and dilate $D$
so that $D\subseteq S$ and $D$ meets each facet of $S$.
Then
\[
 V(D,S[j-1],-S[n-j])=\binom{n}{j} V(D,S[n-1])
\]
if and only if $D$ meets every $(j-1)$-face of $S$.
\end{proposition}
\begin{proof}
Let $\lambda_0,\ldots,\lambda_n$ be the barycentric coordinate
functions of $S$. Thus $\lambda_i$ is affine, equals one at the
$i$th vertex and vanishes at the other vertices. Put
$m_i=\min_{x\in D}\lambda_i(x)$. The halfspaces
$\lambda_i\ge m_i$ enclose a homothet of $S$ with ratio
$1-\sum_i m_i>0$, since the shifted coordinates are nonnegative
and sum to this number. By construction $D$ meets each facet.
Applying the inverse homothety gives the normalization in the
statement. Both sides scale by the same factor. Since $h_D=h_S$
at all facet normals of $S$, the facet formula gives $V(D,S[n-1])=|S|$. By monotonicity and the simplex
formula, equality holds precisely when $h_D=h_S$ on the support of
$S(S[j-1],-S[n-j];\cdot)$.

For clarity, the facets of $S+t(-S)$, $t>0$, have normals for which
the maximum and minimum of the functional on the vertices of $S$
are attained on complementary nonempty sets. Indeed the exposed
face is the sum of the two corresponding faces with the second
reflected and scaled by $t$. Their direction spaces are independent
by affine independence of the vertices. If the two sets have sizes
$p,q$, the sum has dimension $p+q-2$, which equals $n-1$ exactly
when $p+q=n+1$. Its area is a positive constant times $t^{q-1}$.
Comparing the coefficient of $t^{n-j}$ in the surface area measure
selects exactly $p=j$, $q=n-j+1$. Every set of $j$ vertices
occurs by prescribing two distinct values for an affine function.
Thus equality of support functions says exactly that $D$ meets
each of the stated faces.
\end{proof}

For $j\ge2$ cutting off one vertex by a hyperplane parallel to the
opposite facet leaves all the required faces intersected. The resulting
body is not a simplex. The characterization in Theorem~\ref{three}
therefore depends essentially on the repetitions in its lists.

\subsection{A reflected inequality in the plane}
For convex bodies $K,L\subset\R^2$, \cite[Proposition~4.4]{ACO} reads
\begin{equation}\label{planar}
 V(K,L)V(K,-L)\le V(K,L)^2+|K||L|.
\end{equation}
We first record a determinant estimate which will also be used in
Section~\ref{sec:geometry}.

\begin{lemma}\label{det}
Let $H$ be a square matrix with nonnegative entries and column sums
one. Then $\det H\ge1-\sum_i(1-H_{ii})$.
\end{lemma}
\begin{proof}
Independently replace each column by a coordinate unit vector with
probabilities given by the column entries. The expected determinant
equals $\det H$ by multilinearity. If $m$ columns differ from the
respective identity columns, the determinant of the random matrix is
at least $1-m$. Indeed it equals one if $m=0$, is zero if $m=1$,
and is always at least $-1$. Take expectations and use
$\E m=\sum_i(1-H_{ii})$.
\end{proof}

\begin{proposition}\label{triangles}
Equality in \eqref{planar} holds precisely when $K,L$ are triangles
which, after independent translations and positive dilations, can be
placed one inside the other with an entire side common to both.
\end{proposition}
\begin{proof}
Fix $L$ and prescribe $V(K,L)=1$. On this class the right side minus
the left side is strictly concave under Minkowski interpolation
modulo translations. Indeed, for $V(K_1,L)=V(K_2,L)=1$ put
$f=h_{K_1}-h_{K_2}$. Extending the mixed area form by bilinearity,
we have $V(f,L)=0$ and $V(f,f)<0$ unless $f$ is linear. Here are
details of the strict inequality. Take any finite list of bodies
including $K_1,K_2,L$ and let $P$ be their sum. For each function
$g$ in the span of their support functions, $h_P+tg$ is a support
function for small $|t|$, since the coefficients of the summands
remain positive. Apply Minkowski's inequality to this body and $P$
and cancel the terms of degrees zero and one in $t$. This gives
$V(g,P)^2\ge |P|V(g,g)$, so the form is nonpositive on the
hyperplane perpendicular to $P$. It cannot be positive definite on
a two-dimensional subspace. Since $|L|>0$, it follows that the form
is also nonpositive on the hyperplane perpendicular to $L$.
The list can be enlarged arbitrarily. If $V(f,f)=0$,
polarization on the negative semidefinite space perpendicular to $L$
gives $V(f,g)=0$ on that space and hence for all $g$. Taking
$g=h_{K_1},h_{K_2}$ gives $|K_1|=V(K_1,K_2)=|K_2|$.
The equality case of Minkowski's inequality makes them translates.

A zero of the nonnegative deficit must consequently be extreme
modulo translations. If the surface area measure of $K$ had at least
four support points, choose disjoint arcs of positive measure around
four of them. There exists a bounded function $g$, constant on each
arc and zero elsewhere, nonzero on at least one arc, with
\[
       \int_{\mathbb{S}^1} u g(u)\,S_1(K,\mathrm du)=0,\qquad
       \int_{\mathbb{S}^1} h_L(u)g(u)\,S_1(K,\mathrm du)=0,
\]
since these are three scalar equations for four constants.
For small $\eta>0$ the two measures $(1\pm\eta g)S_1(K,\cdot)$
have the same support as $S_1(K,\cdot)$ and zero first moment.
They are therefore surface area measures of convex bodies
\cite[Theorem~8.2.2]{Sch}. The bodies are distinct modulo translations and still have
mixed area one with $L$. By linearity of the planar surface area
measure and Minkowski uniqueness their Minkowski average is a translate
of $K$, a contradiction. Thus $K$ is a triangle, and symmetry gives
the same conclusion for $L$.

Normalize $K\subseteq L$ as in Proposition~\ref{onefree} and
let $\lambda_0,\lambda_1,\lambda_2$ be the barycentric coordinate
functions of $L$. Put
$b_i=\max_K\lambda_i$. Then $V(K,L)=|L|$ and
\[
            V(K,-L)/|L|=\sum_{i=0}^2 b_i-1 .
\]
Indeed the outer normals of $-L$ normalized to width one are
$\nabla\lambda_i$. The facet formula sums $h_K(\nabla\lambda_i)$
after division by $|L|$, and $\sum_i\lambda_i(0)=1$.
Consequently equality in \eqref{planar} is equivalent to
\begin{equation}\label{tri-det}
                   |K|/|L|=\sum_i b_i-2>0 .
\end{equation}
The three maxima must occur at distinct vertices, since two maxima
at one vertex have sum at most one. Index the maximizing vertices
accordingly and form the matrix with their barycentric coordinates as columns.
Its absolute determinant is $|K|/|L|$.

Apply the proof of Lemma~\ref{det} to this matrix. In its pointwise
bound by $1-m$, equality holds for $m=0,1$,
and for $m=2$ precisely when the two changes form a transposition.
For $m=3$ the inequality is strict. The expected lower bound is
$1-\sum_i(1-b_i)=\sum_i b_i-2$. Hence \eqref{tri-det} requires
equality for every outcome of positive probability. Some column
must be fixed. If two are fixed the triangles share a side.
If just one is fixed, the other two changes must be a transposition,
so the other two vertices lie on the opposite side of $L$.
In this latter case let $p$ be the common apex, and let the
base of $K$ be the image of the base of $L$ under $x\mapsto z+\alpha x$,
$0<\alpha\le1$. If $\alpha<1$, the point $z/(1-\alpha)$ belongs to
the base of $L$ by containment of the two intervals. Writing $c=z/(1-\alpha)$, we have $z+\alpha c=c$, so $c$
also belongs to the base of $K$. The image of $p$ is
$z+\alpha p=(1-\alpha)c+\alpha p\in K$. Thus
$z+\alpha L\subseteq K$ with common base. The case $\alpha=1$
is immediate.

Conversely, an inner triangle sharing a whole side with the outer one
already meets all three sides at the two shared endpoints. The two
corresponding columns are fixed and \eqref{tri-det} follows by
expansion along them.
\end{proof}

\section{Relative first variation with two types of arguments}\label{sec:product}
For the remainder of the two-body argument put $\eps=\delta_j(A,B)$.
Our first aim is to pass from the reflection of all $j$ copies of
$A$ in \eqref{def} to the reflection of just one of them. By
simultaneous reflection of all arguments we can ask the same
question about $B$. Accordingly, put
\begin{equation}\label{loss}
 e_A=1-\frac{V(-A,A[j-1],B[n-j])}{nV(A[j],B[n-j])},\qquad
 e_B=1-\frac{V(-B,A[j],B[n-j-1])}{nV(A[j],B[n-j])}.
\end{equation}
Let $\rho(D)=1/r(D,-D)$ be the Minkowski asymmetry of a convex body $D$,
i.e., the least $\lambda>0$ such that $-D$ is contained in a translate of $\lambda D$. Monotonicity and translation
invariance give
\[
 V(-A,A[j-1],B[n-j])\le \rho(A)V(A[j],B[n-j]).
\]
Together with the corresponding estimate for $B$ and the Minkowski
asymmetry bound $\rho(D)\le n$ this gives
\begin{equation}\label{rho}
 0\le n-\rho(A)\le n e_A,\qquad
 0\le n-\rho(B)\le n e_B .
\end{equation}
The geometric facts used here are also recalled in
Section~\ref{sec:geometry}. In particular $0\le e_A,e_B\le1$.

\begin{proposition}\label{endpoint}
With the preceding notation,
\begin{equation}\label{endpointclaims}
 e_A\le6\eps^{1/j},\qquad e_B\le6\eps^{1/(n-j)}.
\end{equation}
At multiplicity one the corresponding loss equals $\eps$.
\end{proposition}

It suffices to prove the assertion for $e_A$. For $j=1$ it follows
from the definition. Assume $j\ge2$. The inclusion in the proof of
\cite[Theorem~1.1]{ACO} involves $n$ copies of a diagonal body.
Applying the relative first-variation theorem directly to these copies
would yield the exponent $1/n$. To obtain $1/j$ we shall use an
inclusion with only $j$ variable arguments.

Let $W$ be a positive multiple of mixed volume in $\R^N$ with $j$
variable arguments and $N-j$ fixed nonempty compact convex sets.
Suppose $X\subseteq Y$ are nonempty compact convex sets in $\R^N$
with $W(X[j])>0$. For any list $\cL$ of $j-1$ nonempty compact
convex sets in $\R^N$ we have
\begin{equation}\label{rfv}
 W(X,\cL)\ge
 \left[1-\left(1-\frac{W(X[j])}{W(Y[j])}\right)^{1/j}\right]W(Y,\cL).
\end{equation}
Indeed, Theorem~\ref{app:rfvthm} in Appendix~\ref{app:relative}
gives \eqref{rfv} with $W(Y,X[j-1])$ in place of $W(Y[j])$. Since
$0<W(X[j])\le W(Y,X[j-1])\le W(Y[j])$, increasing this
denominator decreases the right side. By choosing the $j-1$ entries of $\cL$ we can retain just one
reflected argument.

\subsection{Lists assigned to the parts of a partition}
We adapt the product construction of \cite[Section~3, Lemma~6]{Global},
which in turn builds on \cite[Section~5]{FPS}. In the present problem
the size of a part alone does not determine the arguments at its
embedding. We therefore specify a list for each part.

For a partition $\dd=(d_0,\ldots,d_q)$ of $n$ into positive parts,
$q\ge1$, let $\cM_i$ be a list of $n-d_i$ copies of $A$ or $B$,
in any combination. Write $\cD$ for these data. Put
\begin{equation}\label{F}
 F(\cD)=
 \frac{(qn)!}{(n!)^q \binom{n}{\dd}}\,
 V_{qn}(-\Delta_q\cM_0,\imath_1\cM_1,\ldots,\imath_q\cM_q),
 \qquad \binom{n}{\dd}=\frac{n!}{\prod_i d_i!}.
\end{equation}
Here $\Delta_q,\imath_i:\R^n\to(\R^n)^q$ are the diagonal and
coordinate embeddings, respectively. Thus $\Delta_q x=(x,\ldots,x)$
and $\imath_i x$ has $x$ in block $i$ and zeros elsewhere. Maps act on
each entry of a list. There are exactly $qn$ arguments since
$\sum_{i=0}^q(n-d_i)=qn$.
This expression is invariant under simultaneous permutation of
parts and lists. To interchange the first two embeddings apply
$(x_1,\ldots,x_q)\mapsto(-x_1,x_2-x_1,\ldots,x_q-x_1)$, whose
absolute determinant is one. Block permutations give the other
interchanges. We allow a part of size zero in an expansion. By the
mixed-volume subspace formula \cite[Theorem~5.3.1]{Sch} this part
contributes the factor $V(\cM_i)$ and can then be removed. Indeed,
its $n$ arguments fill one block and the projection deletes that
block, with the factor $\binom{qn}{n}^{-1}$ absorbed in \eqref{F}.
We keep these factors whenever evaluating $F$ before deletion.

All the values $F$ on the positive partitions are positive. By
translation and monotonicity it suffices to use a common ball contained
in the two bodies after translation. Allocate the $n$ coordinate
directions in groups of sizes $d_i$.
In a given direction, use one segment in every embedding except
the one to whose group the direction was assigned. The resulting
$qn$ segments are linearly independent since any $q$ of the $q+1$
block vectors $-\sum_{i=1}^q e_i,e_1,\ldots,e_q$ are independent.
Taking the segments sufficiently short gives the assertion.

\subsection{An averaging inequality}
Let $\cE$ be another partition $\cc=(c_0,\ldots,c_p)$ with lists
$\cL_0,\ldots,\cL_p$ as in \eqref{F}. Consider $n$ distinct labels,
one for each entry of $\cL_0$ and $c_0$ additional labels called
empty. Distribute them uniformly among ordered classes of sizes
$d_0,\ldots,d_q$. Append the entries assigned to class $i$ to
$\cM_i$ and give it a new part equal to the number of empty labels
received. Retain the parts $c_1,\ldots,c_p$ and their lists.
Denote the resulting data by $\cR$.

\begin{lemma}\label{shuffle}
For the operation just defined,
\begin{equation}\label{shuffleineq}
 F(\cE)F(\cD)\le \E F(\cR).
\end{equation}
\end{lemma}
\begin{proof}
Write $b=n-c_0$. In $(\R^n)^{p+q}$ use embeddings $I_i$ into block
$i$, $1\le i\le p$, and $J_i$ into block $p+i$, $1\le i\le q$.
Set $J_0=-\Delta_{p+q}$. For a body $D$ put
\[
 X_D=\{(-\Delta_p x,0):x\in D\},\qquad
 Y_D=\sum_{i=0}^q J_i D .
\]
Then $X_D\subseteq Y_D$, by choosing the same $x$ in every summand.
Use the form
\begin{equation}\label{W}
 W(Z_1,\ldots,Z_b)=
 \frac{((p+q)n)!}{(n!)^{p+q} \binom{n}{\cc}\binom{n}{\dd}}
 V_{(p+q)n}\bigl(Z_1,\ldots,Z_b,
       (I_i\cL_i)_{i=1}^p,(J_i\cM_i)_{i=0}^q\bigr).
\end{equation}
With $Z_a=X_D$ for the successive entries $D$ of $\cL_0$,
the first $pn$ arguments lie in the first $p$ blocks. Projecting
the others to the last $q$ blocks gives $F(\cE)F(\cD)$, since the
subspace factor is $\binom{(p+q)n}{pn}^{-1}$.

Replace each $X_D$ by $Y_D$ and expand. Each of the $b$ entries is
assigned to one class. If class $i$ receives more than $d_i$
entries, the term vanishes by the dimension criterion. Otherwise
let $t_i$ be the remaining capacity of that class. For each fixed
assignment of the distinguishable entries the coefficient multiplying
$F(\cR)$ is
\[
 \frac{n!}{\prod_{a=1}^p c_a!\prod_{i=0}^q t_i!}\,
 \frac{1}{\binom{n}{\cc}\binom{n}{\dd}}
 =\frac{c_0!\prod_i d_i!}{n!\prod_i t_i!}.
\]
This is its probability, since there are $c_0!/\prod_i t_i!$
ways to distribute the empty labels and $n!/\prod_i d_i!$ total
allocations. Thus the enlarged value is $\E F(\cR)$.
Monotonicity proves \eqref{shuffleineq}.
\end{proof}

\subsection{Recovering one reflected argument}
For $\cE$ take the two parts $(n-j,j)$ with lists $A[j]$ and $B[n-j]$,
respectively. Since $\Delta_1$ and $\imath_1$ are both the identity,
\[
 F(\cE)=\frac{V(-A[j],B[n-j])}{\binom{n}{j}}
       =(1-\eps)V(A[j],B[n-j]).
\]
View the parts $d_i$ of $\cD$ as sizes of
classes of $n$ labelled elements. Define three averages on $\cD$.
In each case use $F$ with every completed list of length $n$ still
included.
\begin{itemize}
\item For $P_A F$, select $j$ elements uniformly without replacement.
Remove them from their classes and add one copy of $A$ to the list
of the original class for each removed element. Put the elements
in a new class of size $j$ with list $B[n-j]$.
\item For $P_B F$, interchange $(A,j)$ and $(B,n-j)$ in this rule.
\item For $Q_A F$, remove one uniform element and add one copy of
$A$ to its original list. Make the element a new singleton with list
$(A[j-1],B[n-j])$.
\end{itemize}
In Lemma~\ref{shuffle} the $j$ labels representing copies of $A$
occupy a uniformly distributed subset of the $n$ places. The parts
remaining in their original classes count the other $n-j$ labels.
Hence the expectation there is $P_A F(\cD)$. Interchanging the two
parts of $\cE$ gives $P_B F(\cD)$, with the same left side. Thus
\begin{equation}\label{pf}
 P_A F(\cD),\ P_B F(\cD)\ \ge\ (1-\eps)V(A[j],B[n-j]) F(\cD).
\end{equation}

The third average arises by replacing $j-1$ arguments in
\eqref{rfv} by copies of $A$ embedded in the first block. The
remaining argument gives the reflection in the definition of $e_A$.

\begin{lemma}\label{comparison}
For every partition into positive parts with lists $\cD$ as in \eqref{F},
\begin{equation}\label{key}
 (1-e_A^j)P_A F(\cD)\ge
 (1-\eps)\min\{V(A[j],B[n-j])F(\cD),\,Q_A F(\cD)\}.
\end{equation}
\end{lemma}
\begin{proof}
In \eqref{W} take $p=1$, $b=j$, $X=X_A$, $Y=Y_A$.
Lemma~\ref{shuffle} and its proof give
\[
 W(X[j])=(1-\eps)V(A[j],B[n-j]) F(\cD)>0,\qquad
 W(Y[j])=P_A F(\cD).
\]
In \eqref{rfv} take $\cL$ to consist of $j-1$ copies of $I_1 A$.
The $n$ arguments of $W(X,\cL)$ contained in the first block
are then one copy of $-A$, $j-1$ copies of $A$ and $n-j$ copies
of $B$, all embedded by $I_1$.
Projection gives
\[
 W(X,\cL)=\frac{V(-A,A[j-1],B[n-j])}{\binom{n}{j}}F(\cD)
          =\frac{n(1-e_A)}{\binom{n}{j}}V(A[j],B[n-j]) F(\cD).
\]
In $W(Y,\cL)$ the summand $J_i A$ appends one $A$ to list $i$,
reducing $d_i$ by one. The first block provides the new singleton.
The multinomial coefficient of the resulting partition is
$d_i \binom{n}{\dd}$, since $d_i!$ in the denominator of $\binom{n}{\dd}$ is
replaced by $(d_i-1)!\,1!$. Denote the outcome by $\cR_i$. The
probability of choosing class $i$ in $Q_A$ is $d_i/n$, whence
\[
 W(Y,\cL)=\frac{1}{\binom{n}{j}}\sum_i d_i F(\cR_i)
         =\frac{n}{\binom{n}{j}}Q_A F(\cD).
\]
To make the effect of \eqref{rfv} explicit, put
\[
 r=\left(1-\frac{(1-\eps)V(A[j],B[n-j])F(\cD)}{P_A F(\cD)}
                                                   \right)^{1/j},
 \qquad
 \theta=\min\left\{1,\frac{Q_A F(\cD)}{V(A[j],B[n-j])F(\cD)}\right\}.
\]
Both numbers belong to $[0,1]$ by \eqref{pf} and positivity.
Substitution in \eqref{rfv} and cancellation of $n/\binom nj$
give $1-e_A\ge(1-r)\theta$. Convexity of $t\mapsto t^j$ gives
\[
 e_A^j\le (1-\theta+\theta r)^j\le 1-\theta+\theta r^j.
\]
Multiplying $1-e_A^j\ge\theta(1-r^j)$ by $P_A F(\cD)$ proves
\eqref{key}.
\end{proof}

To prove the estimate for $e_A$ in Proposition~\ref{endpoint},
it suffices to consider
\begin{equation}\label{smallloss}
                     0<\eps\le 6^{-j}.
\end{equation}
Indeed, for $\eps>6^{-j}$ the estimate follows from $e_A\le1$.
If $\eps=0$, the equality assertion of Theorem~\ref{main}, proved
in Section~\ref{sec:eq}, shows that $A$ and $B$ are homothets of a
common simplex $S$. By translation invariance and homogeneity,
\eqref{loss} then gives $e_A=e_B=\delta_1(S)=0$.

\section{Two disjoint samples when \texorpdfstring{$2j\le n$}{2j is at most n}}\label{sec:small}
We first prove the estimate for $e_A$ when $2\le j\le n/2$.
In this section dilate both bodies by the same factor so that
$V(A[j],B[n-j])=1$. The ratios in \eqref{def} and \eqref{loss}
are invariant under this normalization.
Use partitions with all parts $h$ at most $j$ and give each part
the list
\[
                        (A[j-h],B[n-j]).
\]
Both $P_A$ and $Q_A$ preserve this rule. Each removed element reduces
$h$ by one and appends one copy of $A$. At $h=0$ the completed list
contributes the factor $V(A[j],B[n-j])=1$. Thus we may delete zero
parts, and the sizes alone determine $F(\cD)$. Write $f(\dd)=F(\cD)$
and let $P,Q$ denote the operations defining $P_A,Q_A$ on these
sizes. Equations \eqref{pf} and \eqref{key} become
\begin{align}
 Pf(\dd)&\ge(1-\eps)f(\dd),\label{mono}\\
 (1-e_A^j)Pf(\dd)&\ge(1-\eps)\min\{f(\dd),Qf(\dd)\}.\label{keyreduced}
\end{align}

To use \eqref{keyreduced} we need a partition at which splitting
off a singleton costs little on average. Two disjoint samples
produce two interchangeable classes of size $j$. An exchange of
labels in the second sample will then split off a single
label. We first choose the initial partition so that we can
estimate the mean loss even after conditioning on the event that
permits this exchange.

\paragraph{Choice of the initial partition.}
Write $N(\dd)$ for the number of parts of $\dd$. Put $\alpha=6/5$
and choose $\dd$ maximizing
\[
                        f(\dd)\exp(\alpha\eps N(\dd)).
\]
For every partition $\cc$ in our family we therefore have
\begin{equation}\label{maj}
 f(\cc)\le M(\cc):=
 f(\dd)\exp\big(\alpha\eps(N(\dd)-N(\cc))\big).
\end{equation}
The bound $M(\cc)$ increases when the number of parts decreases.
We can therefore control the mean loss relative to this bound by
counting the classes that disappear in the two operations.

Choose independent uniform $j$-element subsets $S,T$ of the $n$
labels and perform $P$ twice, first with $S$, then with $T$.
Write $Y$ for the resulting partition. Let $H$ count the original
classes contained in $S\cup T$, with one added if $S=T$. The
additional term counts the class created at the first step if
it disappears at the second. Hence
\[
 N(Y)=N(\dd)+2-H,\qquad 0\le H\le2j.
\]
Let $p$ be the probability that a uniformly chosen label of a
uniform $2j$-element subset belongs to an original class wholly
contained in that subset. We have $p>0$ since each class has
size at most $j$. Complete $S\cup T$ uniformly to a $2j$-element
subset, which by symmetry is uniform. Every original class counted
in $H$ contributes at least one label to the classes contained in
this enlarged set. Consequently
\begin{equation}\label{classcount}
                 \E H\le 2jp+\binom nj^{-1}.
\end{equation}

Set $x=1-f(Y)/M(Y)$. By \eqref{maj}, $x\ge0$. Since
$M(Y)\ge f(\dd)e^{-2\alpha\eps}$ and
$\E f(Y)\ge(1-\eps)^2 f(\dd)$ by \eqref{mono},
\[
 \E x\le\frac{e^{2\alpha\eps}}{f(\dd)}\E\big(M(Y)-f(Y)\big)
      \le \E e^{\alpha\eps H}-e^{2\alpha\eps}(1-\eps)^2 .
\]
Bound the first exponential by its chord on $0\le H\le2j$.
By \eqref{smallloss}, $2j\alpha\eps\le2/15$. Hence
\[
 \frac{e^{2j\alpha\eps}-1}{2j}
 \le\frac{\alpha\eps}{1-j\alpha\eps}\le\frac{13}{10}\eps,
 \qquad e^{2\alpha\eps}(1-\eps)^2\ge1+\frac14\eps .
\]
For the first inequality compare the exponential series with
$1+t/(1-t/2)$ for $0\le t<2$. For the last one use
$e^{2\alpha\eps}\ge1+2\alpha\eps$ and $\eps\le1/36$.
Since $\binom nj\ge6$, \eqref{classcount} gives
\begin{equation}\label{meanx}
                 \E x\le\frac{13}{10}\eps\,\E H-\frac14\eps
                         \le\frac{13}5 jp\eps .
\end{equation}
The factor $p$ will cancel the probability of the condition on
the class of the exchanged label.

\paragraph{The exchange.}
Given $S,T$, choose $v$ uniformly in $T$ and $w$ independently
and uniformly outside $T$. Replace $T$ by
$T'=(T\setminus\{v\})\cup\{w\}$. Let $Y'$ be the partition obtained
from the two samples $S,T'$ and put $x'=1-f(Y')/M(Y')$.
The map $(T,v,w)\mapsto(T',w,v)$ permutes equiprobable triples
independently of $S$. Thus $\E x'=\E x$.

Let $\mathcal A$ be the event that $S,T$ are disjoint and the
original class of $v$ is contained in $S\cup T$. Conditional on
disjointness, the union is a uniform $2j$-element subset and $v$
is uniform in it. Therefore
\begin{equation}\label{event}
              \Prob(\mathcal A)=p\,\frac{\binom{n-j}{j}}{\binom nj}.
\end{equation}
On $\mathcal A$ the part of the original class of $v$ left after
the first sample is wholly removed by the second sample $T$.
Replacing $T$ by $T'$ leaves precisely $\{v\}$ of this part.
Meanwhile $w$ is removed from its class in $Y$ and the new
sample class still has size $j$. In terms of sizes, $Y'$ is
therefore obtained from $Y$ by splitting off $w$ as a singleton.
If $w$ already formed a singleton, the sizes are unchanged.

Put $z=1-Qf(Y)/M(Y)$.
For each label $i$, let $Y_i$ result from splitting off $i$
in $Y$ and put $x_i=1-f(Y_i)/M(Y_i)\ge0$. The number of parts
increases by zero or one, so $e^{-\alpha\eps}M(Y)\le M(Y_i)\le M(Y)$.
Consequently $0\le 1-f(Y_i)/M(Y)\le\alpha\eps+x_i$ and
\[
 0\le z\le\alpha\eps+\frac1n\sum_i x_i .
\]
On $\mathcal A$, each label in $T$ gives the same sizes as any
label in $S$, because both are whole classes in $Y$. Thus
$\sum_{i\in T}x_i=\sum_{i\in S}x_i\le\sum_{i\notin T}x_i$.
For $w\notin T$ the exchange just described gives $x_w=x'$.
Averaging over the uniform choice of $w$ gives
\[
 z\le\alpha\eps+\frac{2(n-j)}{n}\E[x'\mid S,T,v]
                              \qquad\text{on }\mathcal A .
\]
To estimate the sum of the two losses, let $C(w)$ be the class
containing $w$ in the original partition $\dd$. The involution
$(T,v,w)\mapsto(T',w,v)$ takes $\mathcal A$ onto
\[
 \mathcal A'=\{S\cap T'=\varnothing,\ C(w)\subseteq S\cup T'\}.
\]
It interchanges $x$ and $x'$ and preserves the probability of each
outcome. Hence $\E[\mathbf1_{\mathcal A}x']
=\E[\mathbf1_{\mathcal A'}x]$.
As $\mathcal A$ does not depend on $w$, we obtain
\[
 \E[\mathbf1_{\mathcal A}(x+z)]
 \le\alpha\eps\Prob(\mathcal A)+
 \E\left[\left(\mathbf1_{\mathcal A}+
        \frac{2(n-j)}n\mathbf1_{\mathcal A'}\right)x\right].
\]
Condition on $S,T$, which determine $x$. If they are disjoint,
$\mathcal A'$ requires $w\notin S$, of probability
$(n-2j)/(n-j)$. The conditional expectation of the coefficient of
$x$ is then at most $1+2(n-2j)/n=3-4j/n$.
If they intersect, $\mathcal A$ is impossible and $\mathcal A'$
requires that $v$ be the unique common label. The corresponding
upper bound is $2(n-j)/(nj)\le1\le3-4j/n$. By \eqref{meanx} and
\eqref{event},
\begin{equation}\label{bothlosses}
 \E[x+z\mid\mathcal A]\le
 \left(\alpha+\frac{13}{5}j\binom{2j}{j}\right)\eps .
\end{equation}
Indeed, for $n\ge2j$ and $j\ge2$,
\[
 \left(3-\frac{4j}{n}\right)\frac{\binom nj}{\binom{n-j}{j}}
 =
 2\left(1+\frac{n-2j}{2(n-j)}\right)
 \prod_{i=1}^{j-1}\frac{n-i}{n-j-i}\le\binom{2j}{j}.
\]
To see this, combine the parenthesis with the factor for $i=1$.
Their product is at most $(2j-1)/(j-1)$. After clearing
denominators the difference has numerator
$(n-2j)\big(2j(n-j)-(j-1)(n-1)\big)\ge0$. The remaining factors
are decreasing in $n$. Thus the value at $n=2j$ is an upper bound.

\paragraph{Conclusion.}
One further application of $P$ decreases the number of parts by
at most $j-1$. Thus $Pf(Y)\le M(Y)e^{\alpha(j-1)\eps}$. Using
\eqref{keyreduced} at $Y$ yields
\[
 1-e_A^j\ge(1-\eps)e^{-\alpha(j-1)\eps}
                            \big(1-\max\{x,z\}\big).
\]
Since $\max\{x,z\}\le x+z$, taking conditional expectations on
$\mathcal A$ and using \eqref{bothlosses} gives
\[
 e_A^j\le\left(1+\alpha j+\frac{13}{5}j\binom{2j}{j}\right)\eps
                      \le6^j\eps .
\]
The coefficient in parentheses is $173/5<36$ at $j=2$.
The ratio of consecutive terms $j\binom{2j}{j}$ equals
$2(2j+1)/j\le5$, so the last bound follows by induction.

\section{Interchanging the two bodies when \texorpdfstring{$2j>n$}{2j exceeds n}}\label{sec:large}
Two disjoint samples of size $j$ are now impossible.
Here we use the freedom to choose the lists attached to the parts.
We use $P_B$ to select a partition whose
lists permit a prescribed splitting by Lemma~\ref{shuffle}, with
the two partitions in reversed order. The probability of that split
may be exponentially small in $n$, but its reciprocal has bounded
$j$th root since $n<2j$.

\paragraph{Normalization and removal of completed lists.}
Dilate $A$ to volume one and then $B$ so that
$V(A[n-1],B)=1$. Both $\eps$ and $e_A$ are unchanged. By
Alexandrov--Fenchel, the successive quotients of
$V(A[n-i],B[i])$, $0\le i\le n$, are nonincreasing and the first
is one. Thus every term is at most one. For a lower bound we keep
the first quotient equal to one and use \eqref{adjacent} for the
remaining $n-j-1$ quotients. Since $n/j<2$ and \eqref{smallloss}
holds, $1-n\eps/j>0$. Hence
\begin{align*}
 V(A[j],B[n-j])
 &=\prod_{i=2}^{n-j}\frac{V(A[n-i],B[i])}{V(A[n-i+1],B[i-1])}\\
 &\ge\left(\frac{V(A[j-1],B[n-j+1])}{V(A[j],B[n-j])}\right)^{n-j-1}
 \ge(1-n\eps/j)^{n-j-1}.
\end{align*}
For $j=n-1$ the product is empty and equals one. Bernoulli's
inequality now gives
\begin{equation}\label{normalbound}
 (1-\eps)V(A[j],B[n-j])
 \ge1-\left(1+(n-j-1)\frac nj\right)\eps
 \ge1-2(n-j)\eps .
\end{equation}
Removing a completed list can only increase the value $F$, because
the factor removed is of the form $V(A[n-i],B[i])\le1$.

Let $M$ be the maximum of $F$ over all positive partitions with at
least two parts and all choices of their lists of $A$'s and $B$'s.
This is a finite collection. Every operation used below leaves at
least two positive parts since it splits a part while retaining
another positive part, or removes fewer than $n$ elements and adds
a new class. Thus $M$ bounds the values before and after deletion.

\paragraph{Obtaining a prescribed form of the lists.}
We seek a partition close to the maximum in which the list of
each part of size $h$ contains exactly $j$ copies of $A$. This
requires $h\le n-j$, and the list then has the form
\begin{equation}\label{marked}
                       (A[j],B[n-j-h]).
\end{equation}
The operation $P_B$ puts the sampled labels into a new part with
this property. For each remaining part it appends copies of $B$,
so the number of copies of $A$ stays the same.

Let $N_{\mathrm{exc}}(\cD)$ count the labels in parts whose lists fail
\eqref{marked}. Among all maximizers of
\[
                      F(\cD)-2n\eps M N_{\mathrm{exc}}(\cD)
\]
choose one with the fewest such labels. Denote the result of
one operation $P_B$ followed by removal of completed lists by
$\cD'$. Each of the $N_{\mathrm{exc}}(\cD)$ labels has probability $(n-j)/n$ of
being sampled. Thus
\[
 \E\big(N_{\mathrm{exc}}(\cD)-N_{\mathrm{exc}}(\cD')\big)=\frac{n-j}{n}N_{\mathrm{exc}}(\cD).
\]
By \eqref{pf} and \eqref{normalbound} the expected decrease of
$F$ is at most $2(n-j)\eps F(\cD)$. If $N_{\mathrm{exc}}(\cD)\ge1$, the
expected decrease of the subtracted term is at least this large.
By maximality every outcome must then attain the same maximum.
Some outcome has fewer exceptional labels, a contradiction.
Thus all parts have form \eqref{marked}. Comparing with a maximizer
of $F$ itself, which has at most $n$ exceptional labels, gives
$F(\cD)\ge(1-2n^2\eps)M$. Together with \eqref{normalbound}
this yields
\begin{equation}\label{nearM}
 (1-\eps)V(A[j],B[n-j])F(\cD)\ge(1-\gamma\eps)M,\qquad
                   \gamma=2(n^2+n-j).
\end{equation}

\paragraph{A split with the required lists.}
Consider an arbitrary part $h$ of this $\cD$. Place this part first
in Lemma~\ref{shuffle}, with $\cD$ as the first partition and
$(n-j,j)$ with lists $A[j],B[n-j]$ as the second.
The left side of \eqref{shuffleineq} is
$(1-\eps)V(A[j],B[n-j]) F(\cD)$.
The $n$ labels for allocation now represent $j$ copies of $A$,
$n-j-h$ copies of $B$ and $h$ empty places. The class of size $j$
receives exactly $j-1$ copies of $A$ and one empty place with
probability
\[
                            \frac{jh}{\binom{n}{j}}.
\]
Its resulting part is one and its list is $(A[j-1],B[n-j])$.
The other class receives one copy of $A$, all $n-j-h$ copies of
$B$ and $h-1$ empty places. Its list is $(A[j+1],B[n-j-h])$.
This is exactly the outcome in $Q_A F(\cD)$ obtained by choosing
an element of the original class of size $h$. If $h=1$, the
completed list contributes $V(A[j+1],B[n-j-1])$ in both evaluations.

Subtract the mean in \eqref{shuffleineq} from $M$. By
\eqref{nearM} the difference is at most $\gamma\eps M$. Every
contribution is nonnegative. If $\cR_i$ is the outcome of $Q_A$
for the part $d_i=h$, then
\[
 \frac{jh}{\binom{n}{j}}\bigl(M-F(\cR_i)\bigr)
 \le M-\E F(\cR)\le\gamma\eps M .
\]
Here $\cR$ is the random allocation for the specified part $i$.
Using $h\ge1$ and averaging with weights $d_i/n$ gives
\[
 Q_A F(\cD)\ge\left(1-\frac{\gamma}{j}\binom nj\eps\right)M .
\]
Using $P_A F(\cD)\le M$ in \eqref{key}, applying
\eqref{nearM} to the first entry of the minimum and the preceding
bound to the second, and dividing by $M>0$, we obtain
\[
 1-e_A^j\ge\min\left\{1-\gamma\eps,\,
       (1-\eps)\left(1-\frac{\gamma}{j}\binom nj\eps\right)\right\}.
\]
Since $\binom nj\ge j$, both entries are at least
$1-(1+(\gamma/j)\binom nj)\eps$. Consequently
\[
 e_A^j\le\left(1+\frac{\gamma}{j}\binom nj\right)\eps
 \le\left(1+2(4j-3)\binom{2j-1}j\right)\eps
 \le6^j\eps .
\]
For the second inequality use $n\le2j-1$ and $n-j\le j-1$.
For the last one the coefficient is $31<36$ at $j=2$. The ratio of
consecutive terms $(4j-3)\binom{2j-1}j$ is
\[
              \frac{4j+1}{4j-3}\,\frac{2(2j+1)}{j+1}.
\]
It equals six at $j=2$ and is at most $(13/9)\cdot4<6$ thereafter.
This completes the proof for $e_A$. Interchanging $(A,j)$ and $(B,n-j)$ proves Proposition~\ref{endpoint}.

\section{Banach--Mazur distances and simultaneous approximation by homothetic simplices}\label{sec:geometry}

Both conclusions will follow from the contact directions of the
inclusion $-D\subseteq\rho(D)D$ after a suitable translation.
For simultaneous approximation we need an inscribed simplex
of large volume. For individual approximation we need a bound on
the dilation even when the volume estimate becomes vacuous.
We give both arguments, including a proof of the geometric estimate
of \cite[Proposition~2]{Global}.

\begin{lemma}\label{vol}
For every convex body $D$ in $\R^n$,
\begin{equation}\label{globalgeom}
            \bm(D,S_n)-1\le\frac{45}{16}\big(n-\rho(D)\big).
\end{equation}
If $n-\rho(D)<1$, there is also a simplex $Q_D\subseteq D$ with
\begin{equation}\label{volgeom}
                |Q_D|\ge\big(1-(n-\rho(D))\big)|D|.
\end{equation}
\end{lemma}
\begin{proof}
We recall the contact argument of \cite[Lemma~3]{Global}. Translate
$D$ so that $-D\subseteq\rho(D)D$. The least factor exists by
compactness of the possible translations for bounded factors,
and the translation term can be removed by shifting $D$ by that
term divided by $1+\rho(D)$. Then $0$ lies in its interior, by
$0<w(D,v)\le(1+\rho(D))h_D(v)$ for $v\ne0$.
Among unit vectors satisfying $h_D(-v)=\rho(D)h_D(v)$ the convex
hull contains zero. Otherwise strict separation gives a translation
of the outer body which makes all these inequalities strict,
and the same holds in a neighborhood of these directions.
On its compact complement the original inequalities have a uniform
positive margin, so a sufficiently small such translation permits
a decrease of the factor. The same compactness argument excludes
an empty set of contact directions.

Take a shortest convex representation of zero by contact directions.
Its $m+1$ directions are affinely independent, since otherwise
varying the coefficients along an affine dependence would eliminate
one of them. Multiply them by the positive coefficients and rescale
by a common factor to obtain $u_0,\ldots,u_m$ such that
\[
 \sum_i u_i=0,\quad\sum_i h_D(u_i)=1,\quad
 h_D(-u_i)=\rho(D)h_D(u_i).
\]
The affine functions $\lambda_i(x)=h_D(u_i)-\langle x,u_i\rangle$
are nonnegative on $D$ and sum to one. The sum of their maxima
on $D$ is $1+\rho(D)$. Thus $\rho(D)\le m\le n$, proving also
the bound used in \eqref{rho}. If $m<n$, adjoin $n-m$ identically
zero functions to the $\lambda_i$. For $0\le i\le n$ choose a
point $x_i\in D$ at which $\lambda_i$ attains its maximum $w_i$.
We have
\begin{equation}\label{contacteq}
 0\le\lambda_i(x)\le w_i\le1\quad(x\in D),\qquad
 \sum_{i=0}^n\lambda_i=1,\qquad
 \sum_{i=0}^n(1-w_i)=n-\rho(D).
\end{equation}

\emph{The inscribed volume.}
If $n-\rho(D)<1$, then $m=n$. The vectors $u_i$ span $\R^n$,
so the affine map with components $\lambda_i$ maps $\R^n$
bijectively onto the hyperplane of coordinate sum one. The
inequalities $\lambda_i\ge0$ define a simplex $S\supseteq D$.
In these coordinates its vertices are the coordinate unit vectors.
Let $H$ have columns $(\lambda_k(x_i))_{k=0}^n$. By
Lemma~\ref{det} and \eqref{contacteq},
\[
                      \det H\ge1-\sum_i(1-w_i)>0 .
\]
This determinant is the volume ratio of
$Q_D=\conv\{x_0,\ldots,x_n\}$ to $S$. Indeed $H$ preserves
coordinate sum, and on the hyperplane of sum one it is the affine
map taking the vertices to the $x_i$ in the indicated coordinates.
Since $|S|\ge|D|$, we obtain \eqref{volgeom}.

\emph{Choice of an inscribed simplex for arbitrary asymmetry.}
The points $x_i$ may now be affinely dependent. We want to retain
the information in \eqref{contacteq} while allowing replacements
by arbitrary points of $D$. For this purpose we give a larger
weight to points at which $w_i$ is close to one. Put
\[
                         a_i=\frac{3+5w_i}{4}.
\]
The reason for this choice will appear in the two scalar estimates
below. In $\R^{n+1}$ choose $n+1$ columns of maximum absolute
determinant from the compact set
\begin{equation}\label{columns}
             \{(x,1):x\in D\}\ \cup\
             \{a_i(x_i,1):0\le i\le n\}.
\end{equation}
The first set alone gives a positive maximum. For each column
chosen from the second set fix one index $i$ representing it, and
place the column in position $i$. These indices are distinct,
since a repeated column would make the determinant zero. Fill the
remaining positions with the selected columns from the first set.
Write the columns as $c_i(y_i,1)$, where $c_i=a_i$, $y_i=x_i$ in
the designated positions and $c_i=1$, $y_i\in D$ in the others.

The vertices $y_0,\ldots,y_n$ determine a simplex $P\subseteq D$.
Define the affine functions $\beta_i$ by
\[
             (x,1)=\sum_{i=0}^n\beta_i(x)(y_i,1).
\]
In particular $\sum_i\beta_i=1$, and $x\in P$ precisely when all
$\beta_i(x)\ge0$. Replacing column $k$ by $(x,1)$ multiplies
the determinant by $\beta_k(x)/c_k$, by multilinearity. Replacing
it by $a_i(x_i,1)$ multiplies it by $a_i\beta_k(x_i)/c_k$.
Both replacement columns are permitted in \eqref{columns}, so
\begin{equation}\label{replacement}
   |\beta_k(x)|\le c_k\quad(x\in D),\qquad
   a_i|\beta_k(x_i)|\le c_k\quad(0\le i,k\le n).
\end{equation}

\emph{The outer dilation.}
Let $b_i=-\min_{x\in D}\beta_i(x)$. Since $P\subseteq D$, each
$b_i\ge0$. The inequalities $\beta_i(x)\ge-b_i$ define exactly
\[
                -\sum_i b_i y_i+\left(1+\sum_i b_i\right)P .
\]
Indeed, adding $b_i$ to the coordinates makes them nonnegative
with sum $1+\sum_i b_i$. Thus $\bm(D,S_n)-1\le\sum_i b_i$.

To compare these minima with the maxima in \eqref{contacteq},
expand the original affine functions in the coordinates of $P$,
obtaining
\[
       \lambda_i(x)=\sum_k\lambda_i(y_k)\beta_k(x).
\]
Put $q_i=\sum_k c_k\lambda_i(y_k)$. There are two reasons for
introducing these numbers. First, $\sum_iq_i=\sum_i c_i$ since
the $\lambda_i$ sum to one. Second, evaluating the expansion at
$x_i$ and using \eqref{replacement} gives $q_i\ge a_i w_i$.
We claim that
\begin{equation}\label{coordinatebound}
             b_i+\tfrac54(c_i-q_i)\le\tfrac{45}{16}(1-w_i).
\end{equation}
The added terms on the left cancel upon summation.

For a column from the first set in \eqref{columns},
$b_i\le c_i=1$. The left side of \eqref{coordinatebound} is at most
\[
 \frac94-\frac54a_iw_i
     =\frac{45}{16}(1-w_i)-\frac{(5w_i-3)^2}{16}.
\]
For a designated column, $c_i=a_i$ and $\lambda_i(y_i)=w_i$.
Evaluate the expansion of $\lambda_i$ where $\beta_i=-b_i$.
By nonnegativity on $D$ and \eqref{replacement},
\[
                  0\le-w_ib_i+q_i-a_iw_i.
\]
Thus the left side of \eqref{coordinatebound} is at most
\[
             (1-\tfrac54w_i)b_i+\tfrac54 a_i(1-w_i).
\]
For $w_i\ge4/5$ this is at most $\tfrac52(1-w_i)$, since $a_i\le2$.
For $w_i<4/5$ use $b_i\le a_i$ to obtain the upper bound
\[
 a_i(\tfrac94-\tfrac52 w_i)
       =\frac{45}{16}(1-w_i)-\frac{(5w_i-3)^2}{8}.
\]
This proves \eqref{coordinatebound}. Summing and applying
\eqref{contacteq} gives \eqref{globalgeom}.
\end{proof}

For a convex body $D$ and a simplex $Q$, let $R(D,Q)=1/r(Q,D)$ denote the relative circumradius of $D$
with respect to $Q$, i.e., the least $\lambda>0$ such that a translate of $\lambda Q$ contains $D$.
The facet formula gives
\begin{equation}\label{outer}
                   R(D,Q)=V(D,Q[n-1])/|Q|.
\end{equation}
Indeed, for each vertex of $Q$ choose the outer normal $v_i$ to
the opposite facet with $w(Q,v_i)=1$. The affine function
$h_Q(v_i)-\langle x,v_i\rangle$ equals one at that vertex and
zero at all the others. These $n+1$ functions therefore sum
identically to one, so $\sum_i v_i=0$ and $\sum_i h_Q(v_i)=1$.
The inclusion $D\subseteq z+\lambda Q$ is equivalent to
\[
 h_D(v_i)\le\langle z,v_i\rangle+\lambda h_Q(v_i)
 \qquad(0\le i\le n).
\]
Summation gives $\lambda\ge\sum_i h_D(v_i)$. At this lower bound
the numbers $h_D(v_i)-\lambda h_Q(v_i)$ sum to zero. Since the
facet normals span $\R^n$, the linear map
$z\mapsto(\langle z,v_i\rangle)_{i=0}^n$ is injective. Its image
has dimension $n$ and lies in the hyperplane of coordinate sum
zero, hence equals that hyperplane. A translation attaining equality
in all the support inequalities therefore exists. Finally the
altitude at vertex $i$ is $1/\|v_i\|$, so the opposite facet has
area $n|Q|\,\|v_i\|$. The mixed-volume formula for $V(D,Q[n-1])$
now yields \eqref{outer}.
For $Q\subseteq D$ this is \cite[Lemma~4]{Global}. The general
case also follows from that lemma by applying it to a translate
of $\eta Q$ contained in $D$ for sufficiently small $\eta>0$.
Both sides of \eqref{outer} are then multiplied by $\eta^{-1}$.

\begin{proof}[Proof of the estimates in Theorem~\ref{joint}]
By the symmetry $\delta_j(A,B)=\delta_{n-j}(B,A)$, we may assume that $j\le n-j$.
For $D\in\{A,B\}$ write $s_D=n-\rho(D)$.
By \eqref{rho} and \eqref{endpointclaims},
\[
 s_A\le 6n\eps^{1/j},\qquad s_B\le 6n\eps^{1/(n-j)}.
\]
If $s_A\ge1$, both bounds in \eqref{common} are at least one
since $\eps^{1/j}\le\eps^{1/(n-j)}$. Any two enclosing homothets then suffice.

Suppose $s_A<1$. Choose $Q_A\subseteq A$ as in Lemma~\ref{vol}
and take $S_A,S_B$ to be translates of the least dilates of $Q_A$
containing $A,B$, respectively. By \eqref{outer}, monotonicity
and $|Q_A|\ge(1-s_A)|A|$,
\[
 R(A,Q_A)\le\frac{1}{1-s_A},\qquad
 R(B,Q_A)\le\frac{V(A[n-1],B)}{(1-s_A)|A|}.
\]
The inner simplex $Q_A$ therefore gives $T(A,S_A)\le s_A$.
If $s_B\ge1$, the bound for $B$ in \eqref{common} is immediate.

Suppose also that $s_B<1$. In order to find a translate of a
multiple of $Q_A$ inside $B$, we first fit a translate of a
multiple of $A$ inside $B$. Indeed, choosing $Q_B\subseteq B$
by Lemma~\ref{vol} gives
\[
 R(A,Q_B)\le\frac{V(A,B[n-1])}{(1-s_B)|B|}.
\]
Since $A$ lies in a translate of $R(A,Q_B)Q_B$, the body $B$
contains a translate of $A/R(A,Q_B)$, hence also one of
$Q_A/R(A,Q_B)$. Comparing this simplex with $S_B$ yields
\[
 1-T(B,S_B)\ge\frac{1}{R(A,Q_B)R(B,Q_A)}
 \ge (1-s_A)(1-s_B)
  \frac{|A|\,|B|}{V(A[n-1],B)V(A,B[n-1])}.
\]
For $\eps\le j/n$ the strengthened form of \eqref{cross} gives
\[
 1-T(B,S_B)\ge (1-s_A)(1-s_B)
       \left(1-\frac{n^2}{j(n-j)}\eps(1-\eps)\right).
\]
The gain over the lower bound obtained directly from \eqref{cross}
is $(1-s_A)(1-s_B)n^2\eps^2/(j(n-j))$. For fixed $n,j$ this is
of order $\eps^2$ as $\eps\downarrow0$, since $s_A,s_B\to0$.
For $j=1$, Lemma~\ref{adj} even gives
$1-T(B,S_B)\ge(1-s_A)(1-s_B)(1-n\eps)$.

To obtain \eqref{common} and the dilation estimate following
Theorem~\ref{joint}, set $x=n\eps^{1/(n-j)}$. For $x\ge1/6$ the
bound $T(B,S_B)\le12x$ is immediate. Suppose $x<1/6$. Then
$s_A,s_B\le6x<1$ and $\eps\le j/n$. For $n-j\ge2$,
\[
 \frac{n^2}{j(n-j)}\eps(1-\eps)\le n^2\eps^{2/(n-j)}=x^2.
\]
It follows that
\[
 1-T(B,S_B)\ge (1-6x)^2(1-x^2)
 \ge (1-6x)^2-x^2=(1-5x)(1-7x).
\]
This product estimate already follows from \eqref{cross}, since
$n^2\eps/(j(n-j))\le x^2$ as well.

If $j=n-1$, then $j=1$ and $n=2$. In this case $s_A,s_B\le
n\eps=x$ by Proposition~\ref{endpoint} and \eqref{rho}. The
multiplicity-one bound in Lemma~\ref{adj} gives
$1-T(B,S_B)\ge(1-x)^3\ge1-3x$, which is at least
$(1-5x)(1-7x)$ for $0\le x<1/6$. Thus in either case
\[
 T(B,S_B)\le12x-35x^2\le12x.
\]
At $\eps=0$ both losses vanish, so $A=S_A$ and $B=S_B$.
\end{proof}

\paragraph{From simultaneous to individual approximation.}
If the bound for $T(D,S_D)$ in Theorem~\ref{joint} is $b<1$, then
$\bm(D,S_n)-1\le b/(1-b)$. This gives the desired order for
$b\le1/2$. For $b\ge1$ it gives no information. A bound independent
of the deficit, such as Lassak's estimate
$\bm(D,S_n)\le n+2$ \cite{Lassak}, costs an extra factor of
order $n$. For instance, when $6n\eps^{1/j}=1$, it gives
$\bm(A,S_n)-1\le n+1$, whereas \eqref{da} requires a constant
independent of $n$. Lassak's estimate itself follows by taking
a simplex of maximum volume in $D$. Using only the first set
of columns in \eqref{columns} gives $b_i\le1$ for each of the
$n+1$ coordinates in the proof of Lemma~\ref{vol}. To cover the
intermediate range we use the weighted choice of columns.

\begin{proof}[Proof of the upper estimates in Theorem~\ref{main}]
Apply \eqref{globalgeom} first with $D=A$. By \eqref{rho} and
Proposition~\ref{endpoint},
\[
 \bm(A,S_n)-1\le\frac{45}{16}\,n e_A
 \le\frac{45}{16}\cdot6n\eps^{1/j}\le17n\eps^{1/j}.
\]
The same argument with $D=B$
and $e_B$ gives \eqref{db}.
For a body of multiplicity one, Proposition~\ref{endpoint}
identifies its loss with $\eps$. The coefficient $17$ can then
be replaced by $45/16$.
\end{proof}

The two estimates become bounds for the same body if $A=B$.
In this case one can use the smaller of the two multiplicities.

\begin{corollary}\label{classicaltwo}
Let $D\subset\R^n$ be a convex body and let $1\le j<n$.
For $1\le i<n$ write
\[
 \delta_i(D)=\delta_i(D,D)
     =1-\frac{V(-D[i],D[n-i])}{\binom{n}{i}|D|}.
\]
With $k=\min\{j,n-j\}$ we have
\begin{align*}
 \delta_1(D)&\le6\,\delta_j(D)^{1/k},\\
 \bm(D,S_n)-1&\le17n\,\delta_j(D)^{1/k}.
\end{align*}
The exponent $1/k$ is optimal in both inequalities. The coefficient
in the distance estimate has optimal order in $n$.
\end{corollary}
\begin{proof}
For $A=B=D$ both quantities in \eqref{loss} equal $\delta_1(D)$.
Proposition~\ref{endpoint} proves the first assertion, since
$\delta_j(D)\in[0,1)$ and the smaller upper bound corresponds to
the larger exponent. The same choice in \eqref{da} and \eqref{db}
gives the second assertion. The examples in
Section~\ref{sec:sharp} prove optimality.
\end{proof}

The classical stability theorem \cite[Theorem~1]{Global} gives
smaller constants. Its coefficient in the first estimate is $1$
for $k=1,2$ and $5$ for $k\ge3$. The corresponding coefficients
of $n\,\delta_j(D)^{1/k}$ in the second estimate are $45/16$
and $225/16$, respectively. We cite this theorem for comparison.

\section{Optimality and the range of simultaneous dilation bounds}\label{sec:sharp}
For either individual estimate take $A=B$ centrally symmetric.
Then $\eps=1-1/\binom{n}{j}$. If $P\subseteq A\subseteq z+\lambda P$, after
centering $A$ we have $-P\subseteq z+\lambda P$.
Every $n$-simplex has Minkowski asymmetry $n$. Indeed, with the normalized normals used
in \eqref{outer}, $\sum_i h_P(-v_i)=n+1-\sum_i h_P(v_i)=n$.
Thus $\lambda\ge n$. Since $\eps<1$, the coefficient of the
power of $\eps$ in either \eqref{da} or \eqref{db} must be at
least $n-1$. This proves the assertion about the order in $n$.

\paragraph{Changing just one body.}
Let $S=\conv\{0,e_1,\ldots,e_n\}$, $F_0=\conv\{e_1,\ldots,e_n\}$
and $S_t=\conv(F_0\cup tF_0)$ for $0<t<1$. We claim that
\begin{equation}\label{cut}
                    \delta_j(S_t,S)=\frac jn t^j .
\end{equation}
For $Z=\pm S$, put $\Phi(D)=V(D[j],Z[n-j])$. Since
$S=S_t\cup tS$ with intersection $tF_0$, the valuation identity gives
\[
 \Phi(S_t)=(1-t^j)\Phi(S)+t^j\Phi(F_0).
\]
Indeed, for positive $a,b$ the intersection of $aS_t+bZ$ and
$atS+bZ$ equals $atF_0+bZ$. For a point in both sums, interpolate
its two representations until the first summand lies on the common
cutting hyperplane. The other summand stays in $bZ$ by convexity.
The union is $aS+bZ$. Add volumes and compare coefficients.

For $a,b>0$ the sections of $aF_0\pm bS$ at coordinate sum $a\pm v$,
$0\le v\le b$, are $aF_0\pm v F_0$. Fubini gives their volume
integral with factor $1/\sqrt n$. The simplex formula in dimension
$n-1$ gives coefficients $\binom{n-1}{j}$ and $\binom{n-1}{j}^2$ of
$a^j v^{n-1-j}$ in the respective section volumes divided by
$|F_0|_{n-1}$. Since $|F_0|_{n-1}/\sqrt n=n|S|$, comparison with
the coefficient $\binom{n}{j}\Phi(F_0)$ of $a^j b^{n-j}$ yields
\[
 V(F_0[j],S[n-j])=|S|,\qquad
 V(F_0[j],-S[n-j])=\frac{n-j}{n}\binom{n}{j} |S|.
\]
Using $V(S[j],-S[n-j])=\binom{n}{j}|S|$ proves \eqref{cut}.

\paragraph{Truncating both copies.}
Apply the same valuation identity first to the $j$ arguments and
then to the $n-j$ arguments. The last term vanishes since
$V(F_0[j],-F_0[n-j])=0$, all its arguments being parallel to
the same hyperplane. The other three terms give
\begin{align*}
 \frac{V(S_t[j],-S_t[n-j])}{\binom{n}{j}|S|}
 &=(1-t^j)(1-t^{n-j})+\frac{n-j}{n}t^j(1-t^{n-j})
     +\frac jn(1-t^j)t^{n-j}\\
 &=1-\frac jn t^j-\frac{n-j}{n}t^{n-j} .
\end{align*}
Since $|S_t|=(1-t^n)|S|$, it follows that
\begin{equation}\label{cutboth}
 \delta_j(S_t)
 =\frac{j t^j+(n-j)t^{n-j}-n t^n}{n(1-t^n)}.
\end{equation}
For every fixed $n,j$ the quotient of \eqref{cutboth} by
$t^{\min\{j,n-j\}}$ tends to a strictly positive constant.
In particular $\delta_1(S_t)$ is of order $t$.

\paragraph{The necessary dilation.}
We record the elementary estimate
\begin{equation}\label{cutdistance}
                \bm(S_t,S_n)-1=t+O_n(t^2)\qquad(t\downarrow0).
\end{equation}
Identify a point $\sum_{i=1}^n x_i e_i$ of $\R^n$ with its
column of barycentric coordinates $x=(x_0,\ldots,x_n)^{\mathsf T}$
relative to $S$, where $x_0=1-\sum_{i=1}^n x_i$. Write
$f_0,\ldots,f_n$ for the coordinate unit vectors in $\R^{n+1}$.
In these coordinates $S_t$ is given by $x_i\ge0$,
$\sum_{i=0}^n x_i=1$ and $x_0\le1-t$.
The inner simplex $(1-t)S+te_1$ and outer simplex $S$ give an
upper bound $1/(1-t)$ for the distance. Let
$P\subseteq S_t\subseteq z+\lambda P$ realize that distance in
the original space. Then $1<\lambda\le1+2t$ for small $t$, since
$S_t$ is not a simplex. The center $-z/(\lambda-1)$ of this dilation
lies in $P$, by the support inequalities for $P\subseteq z+\lambda P$.
Thus the maximum of any vertex coordinate on $P$ increases by at
most $2t$ under the dilation. Since all its maxima on $S_t$ are at
least $1-t$, we may index the vertices $p_i$ of $P$ so that
$(p_i)_i\ge1-3t$. These vertices are distinct for small $t$.

Let $H$ be the matrix with columns $p_0,\ldots,p_n$. Since
$\|H-I\|_1\le6t$ in the induced column norm, the geometric series
gives $H^{-1}=I-(H-I)+O_n(t^2)$. The coordinates relative to $P$
are $H^{-1}x$. For $i\ne0$, choose $k\notin\{0,i\}$ and take
$x=(1-t)f_0+tf_k$, the column of the point $te_k\in S_t$. Then
\[
 \min_{x\in S_t}(H^{-1}x)_i
 \le -(1-t)(p_0)_i-t(p_k)_i+O_n(t^2)
 \le -(1-t)(p_0)_i+O_n(t^2).
\]
The remaining minimum is at most zero since $P\subseteq S_t$.
A translate of $\lambda P$ imposes lower coordinate bounds of
sum $1-\lambda$, each at most the corresponding minimum.
Summing gives $\lambda-1\ge(1-t)(1-(p_0)_0)-O_n(t^2)
\ge(1-t)t-O_n(t^2)$, proving \eqref{cutdistance}.

Together with \eqref{cutboth} this proves optimality of the two
exponents in Corollary~\ref{classicaltwo}. The centrally symmetric
example at the beginning of this section already has $A=B$ and
therefore also gives the asserted lower bound on the order of the
distance coefficient in that corollary.

For any simplex $P\supseteq S_t$ we have
$T(S_t,P)\ge1-1/\bm(S_t,S_n)$. Equations \eqref{cut}
and \eqref{cutdistance} therefore force the power $1/j$ in both
the individual and simultaneous estimates for $A$. Interchanging
the roles proves the assertion for $B$. The same example forces
a coefficient at least $(n/j)^{1/j}$ for the bounded loss of $A$.
At $j=1$ this is $n$, proving optimal linear order uniformly over
the indices in Theorem~\ref{joint}. The optimal dependence for
this bounded loss at each fixed interior index remains open here.

\paragraph{Two simplices with different edge lengths.}
We compare Theorems~\ref{main} and \ref{joint} on a family for
which both individual distances are one. With $S$ as above, put
\[
 R_s=\conv\{0,se_1,e_2,\ldots,e_n\},\qquad A=S,\quad B=R_s,\quad s\ge1.
\]
For enclosing homothetic simplices $S_A,S_B$ let
$\lambda_A=1/(1-T(A,S_A))$ and $\lambda_B=1/(1-T(B,S_B))$.
We claim that
\begin{equation}\label{stretch}
 \delta_j(S,R_s)=\frac jn\left(1-\frac1s\right),\qquad
 \min_{S_A,S_B}\max\{\lambda_A,\lambda_B\}=\sqrt{s}.
\end{equation}

The least dilation of $S$ containing $R_s$ up to translation is
$s$, by the width in direction $e_1$ and the inclusion $R_s\subseteq sS$.
By \eqref{outer}, $V(S[n-1],R_s)=s|S|=|R_s|$.
Since $S\subseteq R_s$, monotonicity gives
\[
 s|S|=V(S[n-1],R_s)\le V(S[j],R_s[n-j])\le |R_s|=s|S|.
\]

For $a,b>0$ we compute the coefficient of $a^j b^{n-j}$ in
$|bR_s-aS|$. Write $x=x^+-x^-$, where
$x_i^\pm=\max\{\pm x_i,0\}$. Then $x\in bR_s-aS$ if and only
if $x^+\in bR_s$ and $x^-\in aS$. Indeed, if $x=y-z$ with $y\in bR_s$, $z\in aS$, then
$0\le x^+\le y$ and $0\le x^-\le z$ coordinatewise. Decreasing
coordinates while keeping them nonnegative preserves membership
in each simplex. The converse follows from $x=x^+-x^-$.
Thus in an orthant with $n-j$ positive coordinates the set is
a product of two simplices of dimensions $n-j$ and $j$.
Its volume is $s a^jb^{n-j}/(j!(n-j)!)$ if the first coordinate
is positive and $a^jb^{n-j}/(j!(n-j)!)$ otherwise. The other
orthants contribute different monomials. Exactly
$\binom{n-1}{n-j-1}=\binom{n-1}{j}$ of the $\binom{n}{j}$
orthants in question have positive first coordinate. Since
$|S|=1/n!$, comparison of coefficients gives
\[
 V(-S[j],R_s[n-j])
   =|S|\left(\binom nj+(s-1)\binom{n-1}j\right).
\]
Substitution in \eqref{def} proves the first identity in \eqref{stretch}.

This also gives the sharpness assertion of Lemma~\ref{adj}.
Indeed, the mixed volumes $V(S[n-1],R_s)$ and $V(S,R_s[n-1])$
both equal $s|S|$, and $|R_s|=s|S|$. Thus
\[
 1-\frac{|S|\,|R_s|}{V(S[n-1],R_s)V(S,R_s[n-1])}
       =1-\frac1s=n\delta_1(S,R_s).
\]
As $s$ ranges over $[1,\infty)$, the deficit takes every value
in $[0,1/n)$. Interchanging the bodies gives the case $j=n-1$.

For any pair $A,B$ with enclosing simplices as above, write
$S_B=z+cS_A$, $c>0$. Comparison of the widths of the inner
and outer homothets gives
\[
 \frac{c}{\lambda_B}\le\frac{w(B,u)}{w(A,u)}
                         \le c\lambda_A\qquad(\|u\|=1).
\]
For $S,R_s$ the ratios in directions $e_1,e_2$ are $s$ and $1$.
Hence $\lambda_A\lambda_B\ge s$. Conversely, put $r=\sqrt{s}$.
The inclusions
\[
 r^{-1}R_r\subseteq S\subseteq R_r,\qquad
 R_r\subseteq R_s\subseteq rR_r
\]
show that $S_A=R_r$ and $S_B=rR_r$ attain the minimum.

Thus the least possible value of the larger of the two losses is
$1-s^{-1/2}$. It is positive for every $s>1$ and tends to zero with the deficit
as $s\downarrow1$. As $s\to\infty$ the required
dilation tends to infinity although $\delta_j(S,R_s)<j/n$.
Unbounded dilations can also occur at a fixed deficit. Take $A$
to be a ball and $B$ an ellipsoid with ratio of longest to shortest
axis $s$. Then $\delta_j(A,B)=1-1/\binom nj$ by symmetry, and the
same width comparison gives $\lambda_A\lambda_B\ge s$.

The refinement of \eqref{cross} by the factor $1-\eps$ can fail
for large deficits even for rectangular boxes. Take $n=4$, $j=2$,
$A=[0,1]^4$ and $B=[0,s]\times[0,1]^3$. By symmetry
$\eps=5/6$. Comparing coefficients in
$|aA+bB|=(a+sb)(a+b)^3$ gives
\[
 1-\frac{|A|\,|B|}{V(A[3],B)V(A,B[3])}
 =1-\frac{16s}{(s+3)(1+3s)}\longrightarrow1
 \qquad(s\to\infty).
\]
Thus the bound $4\eps(1-\eps)=5/9$ fails for large $s$.

\section{Stability in the two Ruzsa inequalities}\label{sec:ruzsa}

In the minimization problem of \cite[Theorem~3.2]{ACO} all three
volumes are prescribed. We consider convex bodies $K,L,M\subset\R^n$
of equal volume and apply a common dilation so that
$|K|=|L|=|M|=1$. The excesses over
the two minima are
\begin{align*}
 E_-&=|K+L|\,|K+M|-|L-M|-\bigg(4^n-\binom{2n}{n}\bigg),\\
 E_+&=|K+L|\,|K+M|-|L+M|-(4^n-2^n).
\end{align*}
The coefficients used by Artstein-Avidan, Chor and Ostrover to
identify the minimizers give different information about the three
bodies. Those of total degree different from $n$ control the
relative sizes of homothets that fit inside one another. For the
minus sign, the coefficients of $st^{n-1}$ and $s^{n-1}t$ in
the polynomial below also control the Minkowski asymmetries of
$L$ and $M$. These monomials coincide when $n=2$.

For convex bodies $D,P\subset\R^n$, recall that
\[
 r(D,P)=\max\{\lambda>0:x+\lambda P\subseteq D
                    \text{ for some }x\in\R^n\}
\]
is the relative inradius of $D$ with respect to $P$. The Minkowski
asymmetry of $D$ is
\[
 \rho(D)=\frac{1}{r(D,-D)}
 =\min\{\lambda>0:-D\subseteq x+\lambda D
                    \text{ for some }x\in\R^n\}.
\]
For a simplex $S$ containing $D$, we write
\[
 T(D,S)=1-r(D,S).
\]
Thus $T(D,S)$ measures the relative loss in the dilation factor
when passing from the enclosing simplex $S$ to a largest positive
homothet of $S$ contained in $D$.

\begin{samepage}
\begin{theorem}\label{th:ruzsa}
We have
\begin{equation}\label{eq:ruzsaasym}
 \max\{n-\rho(L),n-\rho(M)\}\le \frac{E_-}{n} .
\end{equation}
There are homothetic simplices $S_K\supseteq K$, $S_L\supseteq L$
and $S_M\supseteq M$ such that
\begin{gather}
 \max\{T(L,S_L),T(M,S_M)\}\le \frac{E_-}{n}
       \qquad(n\ge4),\label{eq:ruzsaLM}\\
 T(K,S_K)\le E_-^{1/n}\qquad(n\ge2).\label{eq:ruzsaK}
\end{gather}
For $n=2,3$ we have, in place of \eqref{eq:ruzsaLM},
\[
 T(L,S_L)\le \frac{E_-}{n},\qquad
 T(M,S_M)\le
 \begin{cases}
  2E_- &\text{if } n=2,\\
  3E_-/5 &\text{if } n=3.
 \end{cases}
\]
For the plus sign, each of $K,L$ contains a translate of the other
multiplied by
\begin{equation}\label{eq:ruzsaplus}
 \max\left\{0,\,1-
 \left(\frac{E_+}{(n-1)(2^n-n)}\right)^{1/n}\right\}.
\end{equation}
The same holds for $K,M$. The coefficient $1/n$ is best possible
in \eqref{eq:ruzsaasym} and in each bound on the loss of scale
in which it occurs. The powers of $E_-$ and $E_+$ are optimal
for each $n$.
\end{theorem}
\end{samepage}

\begin{proof}
\emph{Extracting the coefficients.}
Consider the polynomial
\[
 |K+sL|\,|K+tM|-|sL\pm tM|,\qquad s,t\ge0 .
\]
By the proof of \cite[Theorem~3.2]{ACO}, every coefficient is at
least its value for $K=L=M$ a simplex of volume one. Evaluation at
$s=t=1$ expresses $E_\pm$ as a sum of nonnegative differences of
coefficients.

We first estimate the contribution of the terms of total degree
different from $n$. This contribution is the same for the two signs,
since $|sL\pm tM|$ is homogeneous of degree $n$. Denote it by $nH$.
For $D=L,M$ put
\[
 x_i(D)=V(K[n-i],D[i]),\qquad 0\le i\le n.
\]
We have $x_0(D)=x_n(D)=1$ and $x_i(D)\ge1$ by the classical
mixed-volume inequality. For $i+k\ne n$ the difference at $s^it^k$ is
\[
 \binom ni\binom nk\bigl(x_i(L)x_k(M)-1\bigr).
\]
Since $xy-1\ge(x-1)+(y-1)$ for $x,y\ge1$, we can count the two
contributions at the intersection of each row and column separately.
For fixed $i$ the sum of the weights over $k\ne n-i$ equals
$\binom ni(2^n-\binom ni)$. The same calculation applies to a
column. Thus
\[
 H\ge\sum_{i=1}^{n-1}
 \frac{\binom ni(2^n-\binom ni)}{n}
 \bigl(x_i(L)-1+x_i(M)-1\bigr).
\]
Each weight in this sum is at least $2^n-n$. Indeed, if
$p=\binom ni$ with $1\le i\le n-1$, then $p\ge n$ and
$2^n-p\ge n$, since the remaining $n$ binomial coefficients
are at least one. Hence
\[
 p(2^n-p)-n(2^n-n)=(p-n)(2^n-p-n)\ge0.
\]
In particular, $nH\le E_\pm$ gives, for $D=L,M$,
\begin{equation}\label{eq:ruzsaoff}
 \max\{V(K[n-1],D),V(K,D[n-1])\}
 \le 1+\frac{E_\pm}{n(2^n-n)} .
\end{equation}

To estimate the asymmetries we use all the rows and columns.
Passing to logarithms allows us to interpolate between mixed volumes
of different indices by the Alexandrov--Fenchel inequality.
Since $x-1\ge\log x$ for $x>0$, we have
\begin{equation}\label{eq:ruzsarow}
 H\ge(2^n-n)\sum_{i=1}^{n-1}
       \bigl(\log x_i(L)+\log x_i(M)\bigr).
\end{equation}
Put
\[
 a=x_1(L)=V(K[n-1],L),\qquad b=x_{n-1}(M)=V(K,M[n-1]).
\]
The sequence $(\log x_i(D))_{i=0}^n$ is concave and vanishes at both
endpoints. Interpolation between indices $1,n$ for $L$ and
$0,n-1$ for $M$ gives, for $1\le i\le n-1$,
\[
 \log x_i(L)\ge\frac{n-i}{n-1}\log a,\qquad
 \log x_i(M)\ge\frac{i}{n-1}\log b.
\]
Each set of weights sums to $n/2$. Consequently
\[
 H\ge\frac{n(2^n-n)}2\log(ab)\ge n(n-1)\log(ab),
\]
where $2^n-n\ge2(n-1)$ for $n\ge2$, by induction.

For the minus sign, the coefficient of $st^{n-1}$ vanishes for
equal simplices. Its actual value is $n(nab-V(-L,M[n-1]))$,
nonnegative by \eqref{aco}. Since this term has total degree $n$,
\[
 \frac{E_-}{n}\ge H+nab-V(-L,M[n-1]).
\]
To compare the reflected mixed volume with its unreflected
counterpart, we use \cite[Theorem~3.3, (5)]{ACO}, which gives
\begin{equation}\label{eq:ruzsacross}
 V(L,M[n-1])\le 1+n(ab-1).
\end{equation}
By the definition of $\rho(L)$ and monotonicity,
$V(-L,M[n-1])\le\rho(L)V(L,M[n-1])$. It follows that
\[
 n-\rho(L)\le
 \frac{n(n-1)(ab-1)+nab-V(-L,M[n-1])}{1+n(ab-1)} .
\]
Since
\[
 \frac{ab-1}{1+n(ab-1)}\le 1-\frac1{ab}\le\log(ab),
\]
the right side is at most $H+nab-V(-L,M[n-1])$. This proves
\eqref{eq:ruzsaasym} for $L$. Moreover, \eqref{eq:ruzsacross} and
$H\ge(2^n-n)\log(ab)$ give
\begin{equation}\label{eq:ruzsarecip}
 1-\frac1{V(L,M[n-1])}
 \le \frac{n(ab-1)}{1+n(ab-1)}
 \le n\log(ab)\le\frac{E_-}{2^n-n}.
\end{equation}
Both conclusions hold with $L,M$ interchanged.

\emph{Passing to homothets.}
For convex bodies $D,P$, we use Diskant's inequality \cite[Theorem~7.2.3, (7.28)]{Sch} in the form
\begin{equation}\label{eq:ruzsadiskant}
 r(D,P)\ge x-\left(x^n-\frac{|D|}{|P|}\right)^{1/n},
 \qquad
 x=\left(\frac{V(D[n-1],P)}{|P|}\right)^{1/(n-1)} .
\end{equation}
For completeness, take $D$ polytopal and $0\in\operatorname{int}P$.
Put $D_t=\{z:z+tP\subseteq D\}$. Each defining plane of $D_t$ with
outer unit normal $v$ moves inward at speed $h_P(v)$. Hence for
almost every $0<t<r(D,P)$,
$-\frac{\mathrm d}{\mathrm dt}|D_t|=n V(D_t[n-1],P)$,
by summing the products of facet areas and normal speeds.
Indeed, between changes of the active facets the intersections
of the swept slabs at distinct facets contribute only second order
volume, and the defining offsets are affine in $t$, so there are
only finitely many combinatorial changes. The final set has zero
volume by maximality. From $D_t+tP\subseteq D$ and the
Brunn--Minkowski inequality for $V(\,\cdot\,[n-1],P)^{1/(n-1)}$
we get
\[
 V(D_t[n-1],P)^{1/(n-1)}
 \le |P|^{1/(n-1)}(x-t).
\]
Integration gives $|D|\le |P|\big(x^n-(x-r(D,P))^n\big)$,
which is \eqref{eq:ruzsadiskant}. Approximate an arbitrary $D$
from outside by polytopes. The corresponding maximal scales tend
to $r(D,P)$ by containment and compactness of the translations.

For two bodies of volume one, $x\ge1$. Factoring out $x$ on the
right and using $1-y^{-n/(n-1)}\le n(y-1)/(n-1)$ for $y\ge1$
shows that
\[
 1-r(D,P)
 \le \left(\frac{n}{n-1}\big(V(D[n-1],P)-1\big)\right)^{1/n}.
\]
Apply this in both orders to $K,L$ and to $K,M$. With
\eqref{eq:ruzsaoff} this proves \eqref{eq:ruzsaplus}.

For the minus sign suppose first that $E_-<n$.
By Lemma~\ref{vol} and \eqref{eq:ruzsaasym} choose simplices
$Q_D\subseteq D$ with $1-|Q_D|\le n-\rho(D)\le E_-/n$ for $D\in\{L,M\}$.
For $D\in\{K,L,M\}$ take $S_D$ to be a least enclosing
homothet of $Q_L$. As in the proof of Theorem~\ref{joint},
\eqref{outer} gives
\[
 T(L,S_L)\le 1-|Q_L|,\qquad
 T(M,S_M)\le 1-\frac{|Q_L|\,|Q_M|}
 {V(L,M[n-1])V(M,L[n-1])}.
\]
The first bound gives $T(L,S_L)\le E_-/n$ in every dimension.
In the second bound the two simplex volumes and the reciprocals of
the two mixed volumes all belong to $[0,1]$. Using
$1-xy\le (1-x)+(1-y)$ for $x,y\in[0,1]$ successively gives
\[
 \begin{aligned}
 T(M,S_M)\le{}&
 n-\rho(L)+1-\frac1{V(L,M[n-1])}\\
 &+n-\rho(M)+1-\frac1{V(M,L[n-1])}.
 \end{aligned}
\]
For $n=2$, \eqref{eq:ruzsaasym} and \eqref{eq:ruzsarecip} bound
each of these four terms by $E_-/2$, giving $T(M,S_M)\le2E_-$.

\emph{Simultaneous approximation of $L$ and $M$.}
Suppose $n\ge3$. We now estimate the two lines together, using the
terms of total degree different from $n$ only once. Adding the
estimates for $n-\rho(L)$ and $1-1/V(L,M[n-1])$ with their common
denominator gives
\[
 \begin{aligned}
 n-\rho(L)+1-\frac1{V(L,M[n-1])}
 &\le\frac{n^2(ab-1)+nab-V(-L,M[n-1])}{1+n(ab-1)}\\
 &\le n^2\log(ab)+nab-V(-L,M[n-1]).
 \end{aligned}
\]
Interchanging $L$ and $M$ replaces $ab$ by $x_1(M)x_{n-1}(L)$.
The terms following the logarithms in the two bounds are the
coefficients of $st^{n-1}$ and $s^{n-1}t$, respectively, divided by
$n$. Since these monomials are distinct, the sum of these two terms
is at most $E_-/n-H$. Thus
\[
 T(M,S_M)\le n^2\bigl(\log(ab)+\log(x_1(M)x_{n-1}(L))\bigr)
                 +\frac{E_-}{n}-H.
\]

To bound both logarithms by the same sum in \eqref{eq:ruzsarow},
interpolate now between indices $1$ and $n-1$ for each body.
For $D=L,M$ this gives
\[
 \begin{aligned}
 \sum_{i=1}^{n-1}\log x_i(D)
 &\ge\sum_{i=1}^{n-1}
 \left(\frac{n-1-i}{n-2}\log x_1(D)
       +\frac{i-1}{n-2}\log x_{n-1}(D)\right)\\
 &=\frac{n-1}{2}\bigl(\log x_1(D)+\log x_{n-1}(D)\bigr).
 \end{aligned}
\]
Adding the two estimates and using \eqref{eq:ruzsarow}, we obtain
\[
 H\ge \frac{(n-1)(2^n-n)}{2}
       \bigl(\log(ab)+\log(x_1(M)x_{n-1}(L))\bigr).
\]
For $n\ge4$ we have $2^n\ge4n$ by induction, whence
$(n-1)(2^n-n)/2\ge n^2$. Substitution in the upper bound for
$T(M,S_M)$ gives $T(M,S_M)\le E_-/n$, as asserted in \eqref{eq:ruzsaLM}.
For $n=3$ the coefficient in the last display is $5$, so
\[
 T(M,S_M)\le \frac95 H+\frac{E_-}{3}-H
           \le\frac35 E_-,
\]
since $H\le E_-/3$.

\emph{Approximation of $K$.}
We first estimate the fraction of $S_K$ occupied by $K$.
By \eqref{outer}, monotonicity and \eqref{eq:ruzsaoff},
\[
 |S_K|=\frac{V(K,Q_L[n-1])^n}{|Q_L|^{n-1}}
 \le \frac{\big(1+E_-/(n(2^n-n))\big)^n}{(1-E_-/n)^{n-1}} .
\]
Since $K\subseteq S_K$, the number $x$ in \eqref{eq:ruzsadiskant}
is at most one. For fixed $z>0$ the function
$x\mapsto x-(x^n-z)^{1/n}$ is decreasing on $[z^{1/n},\infty)$,
as differentiation on the interior shows. Hence
\[
 T(K,S_K)^n\le 1-\frac1{|S_K|}
 \le \left(\frac{n-1}n+\frac1{2^n-n}\right)E_-\le E_- .
\]
The middle inequality uses $1-(1-u)^m\le mu$ for $0\le u\le1$
and $1-(1+u)^{-m}\le mu$ for $u\ge0$. The last step uses
$2^n\ge2n$. When $E_-\ge n$, all three bounds
for $T$ are at least one and any enclosing homothets suffice.

\emph{Optimality.}
Take the simplex $S$ and its truncation $S_t$ from
Section~\ref{sec:sharp}, dilating both by a common factor so that
$|S|=1$. Write $D_t=(1-t^n)^{-1/n}S_t$. The calculation of $V(F_0[i],S[n-i])$ in the proof of
\eqref{cut} and the valuation identity there give $V(S_t[i],S[n-i])=1$ for $1\le i<n$.
Consequently
\[
 |D_t+S|=2+\sum_{i=1}^{n-1}\binom ni(1-t^n)^{-i/n}
 =2^n+(2^{n-1}-1)t^n+O_n(t^{2n}).
\]
For $K=D_t$ and $L=M=S$, both excesses equal
$|D_t+S|^2-4^n=O_n(t^n)$. Every enclosing simplex $P$ of $D_t$
satisfies
$T(D_t,P)\ge1-1/\bm(D_t,S_n)=t+O_n(t^2)$
by \eqref{cutdistance}. This proves optimality in
\eqref{eq:ruzsaK}. Also $r(S_t,S)=1-t$, since $S_t$ lies in
a slab of width $1-t$ times the width of $S$ in the direction
normal to the cut and contains a translate of $(1-t)S$.
Thus $1-r(K,L)=1-r(D_t,S)=t+O_n(t^2)$.

For the reverse order take $K=M=S$ and $L=D_t$. Then
\[
 E_+=(2^n-1)(|D_t+S|-2^n)=O_n(t^n),\qquad
 1-r(L,K)=t+O_n(t^2).
\]
Thus the power in \eqref{eq:ruzsaplus} is optimal in both orders.
Interchanging $L$ and $M$ gives the assertion for the pair $K,M$.

For the minus sign keep $L=D_t$ and $K=M=S$. For $1\le i<n$,
\eqref{cut} gives
\[
 V(D_t[i],-S[n-i])
 =\binom ni (1-t^n)^{-i/n}\left(1-\frac in t^i\right).
\]
In the expansion of $|D_t-S|$ the term $i=1$ therefore decreases
by $nt+O_n(t^2)$, and all other changes are $O_n(t^2)$. It follows
that $E_-=nt+O_n(t^2)$. The same lower bound for $T(D_t,P)$ as
above proves that the power one and the coefficient $1/n$ for
$L$ are optimal in every dimension. Interchanging $L,M$ proves
optimality of the power for $M$ and gives the lower bound $1/n$
on its coefficient. This proves sharpness of \eqref{eq:ruzsaLM}
for every $n\ge4$.

For the asymmetry one has $\rho(D_t)=\rho(S_t)=n-t$. Indeed in
vertex coordinates a translate of $-\!S_t$ lies in a dilate of
$S_t$ of ratio $\lambda$ precisely when one can choose a vector $b$
of coordinate sum $1+\lambda$ with $b-x\in\lambda S_t$ for every
$x\in S_t$. Nonnegativity forces $b\ge(1-t,1,\ldots,1)$ coordinatewise,
hence $\lambda\ge n-t$. This vector works at equality, since
$b_0-x_0\le 1-t\le(n-t)(1-t)$. Thus the coefficient in
\eqref{eq:ruzsaasym} is sharp as well.
\end{proof}

\appendix
\section{The relative first-variation inequality}\label{app:relative}
In Lemma~\ref{comparison} the deficit is given for $j$ copies of
the same body. We need an estimate when $j-1$ of these copies
are replaced by prescribed nonempty compact convex sets. For $j\ge2$
the relative first-variation inequality below is stated in
\cite[Theorem~5]{Global}, where it is attributed to Theorem~1 of
the companion manuscript \emph{Relative first variation and
simultaneous replacement in mixed volumes}. We give a proof that
also explains the exponent $1/j$. The fixed arguments reduce the
dimension of a complete intersection to $j$. Restriction to one
further divisor gives the first variation in the denominator.

Let $1\le j\le N$. For fixed nonempty compact convex sets
$C_1,\ldots,C_{N-j}$ in $\R^N$ put
\[
 W(U_1,\ldots,U_j)=V_N(U_1,\ldots,U_j,C_1,\ldots,C_{N-j}).
\]
A common positive factor in this definition is immaterial.

\begin{theorem}\label{app:rfvthm}
Let $X\subseteq Y$ be nonempty compact convex sets in $\R^N$ with
$W(Y,X[j-1])>0$. For every list $\cL=(L_1,\ldots,L_{j-1})$
of nonempty compact convex sets in $\R^N$,
\begin{equation}\label{app:strong}
 W(Y,\cL)-W(X,\cL)
 \le\left(1-\frac{W(X[j])}{W(Y,X[j-1])}\right)^{1/j}W(Y,\cL).
\end{equation}
\end{theorem}

\begin{proof}
For $j=1$ there is equality. Suppose $j\ge2$.
We first describe the passage to intersection numbers. We work
over $\mathbb C$ and use additive notation for divisors.
If $D$ is a Cartier divisor on a projective variety $Z$, we write
$H^0(Z,D)$ for the space of global sections of the line bundle
$\mathcal O_Z(D)$ and $h^0(Z,D)$ for its dimension.

\emph{Simultaneous approximation.}
Approximate all the sets by full-dimensional rational polytopes
in Hausdorff distance. Taking the convex hull of the approximants
to $X$ and $Y$ as the new approximant to $Y$ preserves the inclusion
and the convergence. We may further arrange that all polytopes
have the same smooth normal fan. We use inner normal cones throughout.
Indeed, the normal fan of their
Minkowski sum refines each of their normal fans. It admits a smooth
projective refinement by \cite[Theorem~11.1.9]{CLS}. This refinement
is the normal fan of a lattice polytope. At step $k$ of the approximation add the same positive rational
multiple of this polytope to all the approximants, choosing the
multiple so that the Hausdorff change is less than $1/k$. The fan of each sum is the chosen refinement, since
the fan of a sum is the common refinement. The inclusion persists.
A common dilation clears denominators. By homogeneity it suffices to
prove the inequality for the resulting lattice polytopes.

Let $D_P$ be the divisor associated with such a polytope $P$ on
the smooth projective toric variety of their common fan. The coefficient at a prime invariant divisor
with primitive ray generator $u$ is
$-\min_{x\in P}\langle x,u\rangle$. Thus $D_Y-D_X$ is effective.
The divisors $D_P$ are very ample, and
\begin{equation}\label{app:toric}
 D_{P_1}\cdots D_{P_N}=N!\,V_N(P_1,\ldots,P_N).
\end{equation}
For the divisor construction and ampleness see
\cite[\S\S4.2--4.3 and Theorems~6.1.14--6.1.15]{CLS}.
Identity \eqref{app:toric} follows by polarizing
$D_P^N=N!|P|$ \cite[Theorem~13.4.3]{CLS}, since the displayed
coefficients are additive under Minkowski addition.

\emph{Restriction to a complete intersection.}
Successive general divisors in the systems of
$D_{C_1},\ldots,D_{C_{N-j}}$ cut out a smooth irreducible
$j$-dimensional variety $Z$. For $N=j$ take the toric variety
itself. Write $\alpha,\beta,\lambda_i$ for the restrictions to $Z$ of
the divisor classes of $D_X,D_Y,D_{L_i}$, respectively. Choose a further smooth irreducible
divisor $H$ in the complete linear system of $\beta$ on $Z$.
These choices are possible by Bertini's theorem
\cite[Theorem~II.8.18 and Remark~III.7.9.1]{Hart}.
At each step we may take the section to meet the complement of the
support of $D_Y-D_X$. Indeed, a general hyperplane section of an
irreducible variety of dimension at least two is irreducible and
can avoid containing any of the finitely many divisorial components
of a given proper closed subset. Thus the canonical section
$\sigma$ of $D_Y-D_X$ restricts to a nonzero section on $H$.

Intersection on $Z$ inserts the $N-j$ fixed divisors in
\eqref{app:toric}. Hence
\[
 t=\frac{W(X,\cL)}{W(Y,\cL)}
   =\frac{\alpha\lambda_1\cdots\lambda_{j-1}}
          {\beta\lambda_1\cdots\lambda_{j-1}}\in(0,1].
\]
The mixed volumes are positive for our approximants. If $t=1$
the assertion follows at once. For $t<1$ and a positive integer $m$,
\begin{equation}\label{app:vanishing}
             H^0(Z,m\alpha-i\beta)=0\qquad(i>mt,\ i\in\mathbb Z).
\end{equation}
Indeed, a nonzero section would give an effective divisor, possibly
zero, with intersection number
$(mt-i)\beta\lambda_1\cdots\lambda_{j-1}<0$ with the classes
$\lambda_1,\ldots,\lambda_{j-1}$.
This is impossible, since successive general sections of the
corresponding very ample linear systems give a nonnegative
degree on each component of an effective divisor.

\emph{Counting sections.}
Filter $H^0(Z,m\alpha)$ by order of vanishing along $H$.
For $0\le i\le\lfloor mt\rfloor$ the restriction sequence gives
\[
 0\longrightarrow H^0(Z,m\alpha-(i+1)\beta)
 \longrightarrow H^0(Z,m\alpha-i\beta)
 \longrightarrow H^0(H,(m\alpha-i\beta)|_H).
\]
Here the kernel of restriction consists of sections divisible by
the defining section of $H$ \cite[Proposition~II.6.18]{Hart}.
Multiplication by $\sigma^i|_H$ embeds the last space into
$H^0(H,((m-i)\alpha)|_H)$, since $H$ is integral and
$m\alpha-i\beta+i(\beta-\alpha)=(m-i)\alpha$.
Adding the resulting bounds for the successive differences of
dimensions and using \eqref{app:vanishing} gives
\begin{equation}\label{app:count}
 h^0(Z,m\alpha)\le
 \sum_{i=0}^{\lfloor mt\rfloor} h^0(H,((m-i)\alpha)|_H).
\end{equation}

For an ample divisor $D$ on a projective variety of dimension $d$,
the leading term of $h^0(mD)$ is $m^d D^d/d!$, with error
$O(m^{d-1})$ \cite[Example~1.2.19]{Laz}. On $H$ the top intersection
of $\alpha|_H$ is $\beta\alpha^{j-1}$. Since $m-i\ge m(1-t)$,
the sum of the errors on the right of \eqref{app:count} is
$O(m^{j-1})$. Multiply by $j!/m^j$ and let $m$ tend to infinity.
The Riemann sum gives
\[
 \alpha^j\le j\beta\alpha^{j-1}\int_0^t(1-s)^{j-1}\,\mathrm ds
           =\bigl(1-(1-t)^j\bigr)\beta\alpha^{j-1}.
\]
Thus $W(X[j])\le(1-(1-t)^j)W(Y,X[j-1])$ by \eqref{app:toric}.
Solving for $1-t$ and multiplying by $W(Y,\cL)$ gives
\eqref{app:strong}. In this form the only denominator is
$W(Y,X[j-1])$, positive by hypothesis. Undo the common dilation
and pass to the limit by continuity. This also covers
lower-dimensional sets and lists $\cL$ with $W(Y,\cL)=0$.
\end{proof}

\begin{samepage}
\paragraph{The case of two variable arguments.}
For $j=2$ there is a direct proof. First take all sets with interior
and put $t=W(X,L_1)/W(Y,L_1)$. Apply Alexandrov--Fenchel
to $X+sL_1$ and $tY+sL_1$ with $s>0$. By the definition of $t$,
the three mixed volumes have the same increment
$u=2sW(X,L_1)+s^2W(L_1,L_1)$. Thus
\[
 \bigl(tW(X,Y)+u\bigr)^2
 \ge\bigl(W(X,X)+u\bigr)\bigl(t^2W(Y,Y)+u\bigr).
\]
Cancel $u^2$, divide by $u$ and let $s\to\infty$. This gives
\[
 W(X,X)\le 2tW(X,Y)-t^2W(Y,Y)\le(2t-t^2)W(X,Y),
\]
which is \eqref{app:strong} for $j=2$. Approximation again removes
the interior assumption.

For $j=3$ and sets with interior, apply the two-argument estimate
first to $(U,V)\mapsto W(U,V,X)$ with the list $(L_1)$, then
to $(U,V)\mapsto W(U,V,L_1)$ with the list $(L_2)$.
This gives
\[
 \left(1-\frac{W(X,L_1,L_2)}{W(Y,L_1,L_2)}\right)^4
 \le \left(1-\frac{W(X,X,L_1)}{W(Y,X,L_1)}\right)^2
 \le 1-\frac{W(X[3])}{W(Y,X[2])}.
\]
Each further replacement takes another square root. Thus iteration
gives the exponent $2^{1-j}$, strictly smaller than $1/j$ for
$j\ge3$.
\end{samepage}

\pdfbookmark[1]{References}{references}


\begin{thebibliography}{99}\small\raggedright
\bibitem{ACO} S. Artstein-Avidan, A. Chor and Y. Ostrover,
New Godbersen-type inequalities and their relatives,
\href{https://arxiv.org/abs/2612.40030v1}{arXiv:2612.40030v1} (2026).
\bibitem{CLS} D. A. Cox, J. B. Little and H. K. Schenck,
\emph{Toric Varieties}, Graduate Studies in Mathematics \textbf{124},
American Mathematical Society, Providence, RI, 2011.
\bibitem{FPS} O. Friedland, E. Putterman and M. Szusterman,
The equality case in Godbersen's inequality and its generalizations,
\href{https://arxiv.org/abs/2610.04527v2}{arXiv:2610.04527v2} (2026).
\bibitem{FKMW} F. Fry\v{s}, J. Kotrbat\'y, M. A. Mouamine and S. Wang,
Higher-order Godbersen inequality and a characterization of simplices
via the face lattice,
\href{https://arxiv.org/abs/2610.06806v2}{arXiv:2610.06806v2} (2026).
\bibitem{Hart} R. Hartshorne, \emph{Algebraic Geometry},
Graduate Texts in Mathematics \textbf{52}, Springer, New York, 1977.
\bibitem{Global} D. Hug and M. Szusterman,
\emph{Global stability for individual Godbersen inequalities},
research draft, 19 December 2026.
\bibitem{KM} J. Kotrbat\'y and M. A. Mouamine,
Godbersen's conjecture and the $L_p$-Rogers--Shephard inequality,
\href{https://arxiv.org/abs/2607.20387v2}{arXiv:2607.20387v2} (2026).
\bibitem{Lassak} M. Lassak, Approximation of convex bodies by
inscribed simplices of maximum volume, \emph{Beitr. Algebra Geom.}
\textbf{52} (2011), 389--394.
\href{https://doi.org/10.1007/s13366-011-0026-x}{doi:10.1007/s13366-011-0026-x}.
\bibitem{Laz} R. Lazarsfeld, \emph{Positivity in Algebraic Geometry I},
Ergebnisse der Mathematik und ihrer Grenzgebiete (3) \textbf{48},
Springer, Berlin, 2004.
\bibitem{Sch} R. Schneider, \emph{Convex Bodies: The Brunn--Minkowski
Theory}, second expanded edition, Cambridge University Press, 2014.
\end{thebibliography}
\end{document}